\documentclass[12pt]{amsart}
\usepackage[utf8]{inputenc}
\usepackage{amsfonts}
\usepackage{amssymb}
\usepackage{amsmath}
\usepackage[english]{babel}
\usepackage{amsthm}
\theoremstyle{plain}
\newtheorem{theorem}{Theorem}[section]
\newtheorem{maintheorem}{Theorem}
\newtheorem{corollary}[theorem]{Corollary}
\newtheorem{lemma}[theorem]{Lemma}
\newtheorem{proposition}[theorem]{Proposition}
\theoremstyle{definition}

\newtheorem{conjecture}[theorem]{Conjecture}
\newtheorem{remark}[theorem]{Remark}

\usepackage{geometry}
\numberwithin{equation}{section} 

\usepackage{lipsum}

\usepackage[colorlinks, citecolor=blue,pagebackref,hypertexnames=false]{hyperref}

\newcommand{\Rea}{\operatorname{Re}}
\newcommand{\Ima}{\operatorname{Im}}

\newcounter{comcount}

\begin{document}

\title[Resolvent growth and Bochner--Riesz summability]{Resolvent Growth, Bochner--Riesz Summability, and the Fefferman Obstruction} 
\date{}
\author{Dangyang He, Adam Sikora}  

\address{Dangyang He, Department of Mathematics, Sun Yat-sen (Zhongshan) University,\protect\newline Guangzhou, 510275, P.R. China}
\email{hedy28@mail.sysu.edu.cn, dangyang.he@hdr.mq.edu.au}
\address{Adam Sikora, School of Mathematical and Physical Sciences,\protect\newline Macquarie University, NSW 2109, Australia}
\email{adam.sikora@mq.edu.au}




\begin{abstract}
We establish an almost equivalence between Bochner--Riesz
summability and complex resolvent estimates for non-negative
self-adjoint operators, including off-diagonal estimates and
negative summability orders. The critical orders coincide,
although the corresponding endpoint estimates may differ.
For the Euclidean Laplacian in dimensions $n\geq2$,
the normalised $L^p$ resolvent norm is uniformly bounded
if and only if $p=2$, providing a resolvent analogue of
Fefferman's ball multiplier theorem.
In $\mathbb R^2$, we determine its sharp logarithmic and
power growth near the spectrum.
For the Bessel operator, uniform bounds hold precisely in
the open Herz range, with sharp logarithmic growth at its
finite endpoints and power growth beyond them.
In higher dimensions, we obtain sharp resolvent estimates
under a logarithmic refinement of critical local smoothing
for the wave equation.
\end{abstract}


\maketitle

\tableofcontents



\section{Introduction}\label{sec:intro}

We study the relationship between Bochner--Riesz summability and the growth
of the complex resolvent near the spectrum. Our main results identify
their common critical order and describe the contrasting endpoint
behaviour of the Euclidean Laplacian and its radial part.

Let $L$ be a non-negative self-adjoint operator on $L^2(X,\mu)$, where
$(X,\mu)$ is a $\sigma$-finite measure space and
$\sigma(L)\subseteq[0,\infty)$. Write
\[
B_R^\beta(L)=\Bigl(1-\frac{L}{R}\Bigr)_+^{\beta},\qquad R>0.
\]
For $1<p,q<\infty$, $\beta>-1$, and $\kappa\geq0$, we consider
the estimates
\begin{align}\tag{$\mathrm{BR}_{p,q}^{\beta,\kappa}$}\label{BR-pq}
\sup_{R>0}R^{-\kappa}
\left\|B_R^\beta(L)\right\|_{p\to q}<\infty
\end{align}
and
\begin{align}\tag{$\mathrm{R}_{p,q}^{\beta,\kappa}$}\label{R-pq}
\|(L-z)^{-1}\|_{p\to q}
\leq C\frac{|z|^{\kappa+\beta}}{d(z)^{1+\beta}},
\qquad z\notin[0,\infty),\qquad
d(z)=\operatorname{dist}\bigl(z,[0,\infty)\bigr).
\end{align}
Much of this paper focuses on the diagonal case $p=q$ with $\kappa=0$.
In this setting, we abbreviate these estimates as
$(\mathrm{BR}_p^\beta)$ and $(\mathrm{R}_p^\beta)$, respectively.
The spectral theorem gives $(\mathrm{R}_2^0)$ with constant $1$.

Resolvent estimates have long been connected with restriction and
spectral multiplier theory, notably through the uniform Sobolev
inequalities of Kenig, Ruiz and Sogge~\cite{KRS}. Subsequent developments
include sharp Euclidean estimates by Kwon and Lee~\cite{KwonLee},
analogous estimates on compact manifolds by Dos Santos Ferreira,
Kenig and Salo~\cite{DKS} and Bourgain, Shao, Sogge and Yao~\cite{BSSY},
estimates for orthonormal systems by Frank and Sabin~\cite{FrankSabin},
and uniform Sobolev estimates on asymptotically conic manifolds
by Guillarmou and Hassell~\cite{GH}.

Diagonal resolvent growth was studied by Davies~\cite{Davies1995},
Jensen and Nakamura~\cite[Theorem~1.5]{JeNa}, and
Pang~\cite[Theorem~2.6]{Pang} in the context of heat kernel estimates
and Schr\"odinger operators. The development of sharp spectral
multiplier theory based on restriction estimates, in particular
the work of Chen, Ouhabaz, Yan and the second author~\cite{COSY}
and Guillarmou, Hassell and the second author~\cite{GHS},
motivates a direct comparison between resolvent growth and
Bochner--Riesz summability. Our first result establishes this
connection without any geometric or kernel assumptions.
For related results on negative-order Bochner--Riesz means
and uniform Sobolev inequalities, see also the work of
Yan, Yao and the second author~\cite{SYY}.

\begin{maintheorem}[see Theorem~\ref{thm:almost}]\label{thm:A}
Let $L\geq0$ be self-adjoint on $L^2(X,\mu)$, and let
$1<p,q<\infty$.
For every $\beta>-1$ and $0\leq\kappa<1$,
\[
\eqref{BR-pq}
\Longrightarrow \eqref{R-pq}.
\]
Conversely, if $\alpha\geq-1$ and $\kappa\geq0$, then
\[
(\mathrm{R}_{p,q}^{\alpha,\kappa})
\Longrightarrow \eqref{BR-pq}
\qquad\text{for every }\beta>\alpha.
\]
\end{maintheorem}

In particular, the critical orders coincide:
\[
\inf\{\beta\geq0:(\mathrm{BR}_p^{\beta})\ \text{holds}\} =
\inf\{\alpha\geq0:(\mathrm{R}_p^{\alpha})\ \text{holds}\}.
\]
For the Euclidean Laplacian, this identifies the critical resolvent
order with $\max\{0,\,n|1/p-1/2|-1/2\}$ in the range where the
Bochner--Riesz conjecture is known to hold. In particular, by the
theorem of Carleson and Sj\"olin~\cite{CS}, this is valid for all
$1<p<\infty$ in dimension two.

The strict inequality in the converse is essential; see
Propositions~\ref{KLe} and~\ref{prop1111} and Remark~\ref{rem:endpoint}.
For example, when $n=2$ and $1\leq p<4/3$, at the critical order
$\beta=2|1/p-1/2|-1/2$, the estimate $(\mathrm{BR}_p^\beta)$
fails, whereas $(\mathrm{R}_p^\beta)$ holds.
Interestingly, in dimension two, for $4/3\leq p\leq4$,
$(\mathrm{BR}_p^\beta)$ and $(\mathrm{R}_p^\beta)$ are equivalent
even at the endpoint $\beta=0$.
For $p\neq2$, both estimates hold for $\beta>0$ and fail for
$\beta=0$, while for $p=2$ both hold at order zero as well.

At order zero, Fefferman's ball multiplier theorem~\cite{Feff}
establishes the failure of $(\mathrm{BR}_p^0)$ for $p\neq2$
in dimensions $n\geq2$. Theorem~\ref{thm:A} does not settle
the corresponding resolvent endpoint, which requires a separate result.

\begin{maintheorem}[see Theorem~\ref{thm2}]\label{thm:B}
Let $n\geq2$ and $1<p<\infty$, and let $\Delta$ be the Laplace
operator on $\mathbb R^n$. Then
\begin{equation*}
    \sup_{z\notin[0,\infty)}d(z)
    \|(\Delta-z)^{-1}\|_{L^p(\mathbb R^n)\to L^p(\mathbb R^n)}
    <\infty
\end{equation*}
if and only if $p=2$. Moreover, for $p\neq2$, the normalised
resolvent norm diverges along every sequence with $d(z)/|z|\to0$.
\end{maintheorem}

The proof of the curvature obstruction relies on the theorem of
Kenig and Tomas~\cite{KT}, together with de Leeuw's restriction
theorem~\cite{deLee}; see Remark~\ref{rem:mechanism}. In the plane,
we also determine the exact rate of divergence.

\begin{maintheorem}[see Theorem~\ref{thm:planar-log}]\label{thm:C}
Let $\Delta$ be the Laplace operator on $\mathbb R^2$.
For every $4/3\leq p\leq4$, there are constants $c_p,C_p>0$
such that, for all $z\notin[0,\infty)$,
\[
c_p\Bigl(\log\frac{e|z|}{d(z)}\Bigr)^{\sigma_p}
\leq d(z)\bigl\|(\Delta-z)^{-1}\bigr\|_{L^p(\mathbb R^2)\to L^p(\mathbb R^2)}
\leq C_p\Bigl(\log\frac{e|z|}{d(z)}\Bigr)^{\sigma_p},
\qquad \sigma_p=\Bigl|\frac1p-\frac12\Bigr|.
\]
For $1\leq p<4/3$ or $4<p\leq\infty$, the normalised norm
diverges at a power rate of order
$(|z|/d(z))^{2\sigma_p-1/2}$ as $d(z)/|z|\to0$.
\end{maintheorem}

For $p\neq2$, the growth is therefore logarithmic precisely in the range
where the planar Bochner--Riesz critical order vanishes. This endpoint
behaviour is closely related to the annular estimates of
C\'ordoba~\cite{Cordoba} and Carbery and Seeger~\cite{CarbSee},
the quantitative annular lower bounds of Beltr\'an, Carbery,
Roncal and Seeger~\cite{BCRS}, and the square-function methods
of Carbery~\cite{Carbery}.

We also establish a higher-dimensional version of the above result
under additional assumptions on local smoothing estimates for the
wave equation; see Section~\ref{sec:higher} below.

The radial problem exhibits a different endpoint behaviour.
We consider the Hankel model associated with the classical Herz
range~\cite{Herz}; see also the characterisations of Hankel
multipliers by Garrig\'os and Seeger~\cite{GarSee}.

\begin{maintheorem}[see Theorem~\ref{thm:bessel}]\label{thm:D}
Let $d\geq1$, $d\mu_d(r)=r^{d-1}\,dr$, and let $\mathcal L_d$ be
the non-negative regular Hankel realisation of
$-\partial_r^2-(d-1)r^{-1}\partial_r$ on $L^2(\mu_d)$.
For $1<p<\infty$,
\[
\sup_{z\notin[0,\infty)}d(z)
\|(\mathcal L_d-z)^{-1}\|_{p\to p}<\infty
\quad\Longleftrightarrow\quad
\left|\frac1p-\frac12\right|<\frac1{2d}.
\]
If $d>1$, set $p_-=2d/(d+1)$ and $p_+=2d/(d-1)$.
Then, for sufficiently small $\varepsilon>0$,
\[
\varepsilon\|(\mathcal L_d-1-i\varepsilon)^{-1}\|_{p\to p}
\asymp_{d,p}
\begin{cases}
1,&p_-<p<p_+,\\
\bigl(\log(1/\varepsilon)\bigr)^{(d-1)/(2d)},&p=p_\pm,\\
\varepsilon^{1/2-d|1/p-1/2|},
    &1<p<p_-\text{ or }p_+<p<\infty.
\end{cases}
\]
All operator norms are taken on $L^p((0,\infty),\mu_d)$.
\end{maintheorem}

The uniform boundedness range coincides with the classical Herz
range for the spectral cutoffs $E_{\mathcal L_d}([0,t))$.
In the plane, the normalised resolvent norm remains bounded on radial
functions for $4/3<p<4$, whereas on the full space it grows
logarithmically for every $p\neq2$ in this interval.
At the endpoints $p=4/3$ and $p=4$, the logarithmic growth rates
in the radial and full-space settings coincide.
For $1<p<4/3$ or $4<p<\infty$, \eqref{eq:bessel-outside}
and duality show that power growth is already present in the
radial setting.

\medskip
\noindent
\emph{Organisation of the paper.}
Sections~\ref{sec:equiv}, \ref{sec:failure}, \ref{sec:bessel}, and
\ref{sec:planar} are devoted to the proofs of
Theorems~\ref{thm:A}, \ref{thm:B}, \ref{thm:D}, and~\ref{thm:C},
respectively.
Section~\ref{sec:higher} studies resolvent growth in higher-dimensional
Euclidean spaces.
Section~\ref{sec:restriction} establishes abstract critical resolvent
bounds under spectral restriction estimates and finite propagation speed.

\medskip
\noindent
\emph{Notation.}
Throughout the paper, unless otherwise stated, $1<p<\infty$,
$p'=p/(p-1)$, $\sigma_p=|1/p-1/2|$, and
$\Delta=-\sum_j\partial_j^2$.
All $L^p$ bounds refer to extensions that agree with the $L^2$ spectral
operators on $L^p\cap L^2$.
We write $A\lesssim B$ if $A\leq CB$ for some constant $C>0$
depending only on the stated parameters, and $A\asymp B$ if
$A\lesssim B$ and $B\lesssim A$.
Constants denoted by $c$ and $C$ may change from line to line.

\section{Almost equivalence of Bochner--Riesz and resolvent estimates}
\label{sec:equiv}

Let $(X,\mu)$ be a $\sigma$-finite measure space and let
$L\geq0$ be self-adjoint on $L^2(X,\mu)$. Recall the notation
\[
B_R^\beta(L)=\left(1-\frac{L}{R}\right)_+^\beta,
\qquad d(z)=\operatorname{dist}(z,[0,\infty)).
\]
For $\beta=0$, $B_R^0(L)=\mathbf{1}_{[0,R)}(L)$.
We consider Bochner--Riesz means of order $\beta>-1$.
For negative orders, the multiplier is set equal to zero
at the endpoint $\lambda=R$, and its $L^p\to L^q$ boundedness
is understood in terms of the bilinear form
\[
\langle B_R^\beta(L)f,g\rangle
=\int_{[0,R)}\left(1-\frac{\lambda}{R}\right)^\beta\,
d\langle E_L(\lambda)f,g\rangle.
\]

The following theorem establishes an almost equivalence between
Bochner--Riesz summability and resolvent growth.

\begin{theorem}\label{thm:almost}
Let $1<p,q<\infty$. For every $\beta>-1$ and $0\leq\kappa<1$,
\[
\eqref{BR-pq}
\Longrightarrow \eqref{R-pq}.
\]
Conversely, if $\alpha\geq-1$ and $\kappa\geq0$, then
\[
(\mathrm{R}_{p,q}^{\alpha,\kappa})
\Longrightarrow \eqref{BR-pq}
\qquad\text{for every }\beta>\alpha.
\]
\end{theorem}

\begin{proof}
We first prove the forward implication. For $\lambda\geq0$,
differentiating $((t-\lambda)/(t-z))^{\beta+1}$ with respect
to $t$ and integrating over $(\lambda,\infty)$ gives
\[
\frac1{\lambda-z}
=(\beta+1)\int_0^\infty
\frac{t^\beta}{(t-z)^{\beta+2}}
\left(1-\frac{\lambda}{t}\right)_+^\beta\,dt.
\]
Here and below, we use the principal branch of complex powers.
By the spectral theorem, we obtain
\begin{equation}\label{eq:R-BR}
(L-z)^{-1}
=(\beta+1)\int_0^\infty
\frac{t^\beta}{(t-z)^{\beta+2}} B_t^\beta(L)\,dt,
\end{equation}
where the integral is understood in the sense of weak $L^2$
pairings. The assumed Bochner--Riesz estimate \eqref{BR-pq}
therefore yields
\[
\|(L-z)^{-1}\|_{p\to q}
\lesssim\int_0^\infty
\frac{t^{\beta+\kappa}}{|t-z|^{\beta+2}}\,dt.
\]

Set $r=|z|$. If $\Rea z\leq0$, then
$|t-z|\gtrsim t+r$ and $d(z)=r$. Hence
\[
\int_0^\infty\frac{t^{\beta+\kappa}}{|t-z|^{\beta+2}}\,dt
\lesssim r^{\kappa-1}
\int_0^\infty\frac{u^{\beta+\kappa}}{(1+u)^{\beta+2}}\,du
\lesssim r^{\kappa-1}.
\]
The last integral converges since $\beta+\kappa>-1$ and
$\kappa<1$.

If $\Rea z>0$, we split the integral into three parts,
corresponding to $(0,r/2)$, $(r/2,2r)$ and $(2r,\infty)$.
The first and third integrals are bounded by $Cr^{\kappa-1}$,
and hence by $Cr^{\beta+\kappa}/d(z)^{1+\beta}$, since
$d(z)\leq r$ and $\beta+1>0$.
For the middle integral, using $d(z)=|\Ima z|$, we obtain
\[
\begin{aligned}
\int_{r/2}^{2r}
\frac{t^{\beta+\kappa}}{|t-z|^{\beta+2}}\,dt
&\lesssim r^{\beta+\kappa}
\int_{\mathbb R}
\frac{du}{(u^2+d(z)^2)^{(\beta+2)/2}}\\
&\lesssim\frac{r^{\beta+\kappa}}{d(z)^{1+\beta}}.
\end{aligned}
\]
This proves \eqref{R-pq}.

We now prove the converse implication.
Now assume $(\mathrm{R}_{p,q}^{\alpha,\kappa})$ and fix $\beta>\alpha$.
Let $\Gamma_t$ be the counterclockwise open circular arc
$z=te^{i\theta}$, $0<\theta<2\pi$.
Integrals over this arc are understood as improper integrals,
obtained by restricting to $\varepsilon\leq\theta\leq2\pi-\varepsilon$
and letting $\varepsilon\downarrow0$. We claim that
\begin{equation}\label{eq-contour1}
B_t^\beta(L)=-\frac1{2\pi i}
\int_{\Gamma_t}\left(1-\frac{z}{t}\right)^\beta(L-z)^{-1}\,dz.
\end{equation}

We first verify the scalar identity for $\lambda\neq t$.
Apply Cauchy's integral formula to $F(z)=(1-z/t)^\beta$
on the circle $|z|=r<t$. For $0\leq\lambda<r$,
\[
\frac1{2\pi i}\oint_{|z|=r}\frac{F(z)}{z-\lambda}\,dz
=\left(1-\frac{\lambda}{t}\right)^\beta.
\]
For $\lambda>t$, the same integral vanishes.
Since $\beta>-1$ and $\lambda\neq t$, dominated convergence
allows us to pass to the limit $r\uparrow t$, proving the
scalar version of \eqref{eq-contour1}.

If $\beta>0$, the scalar identity also holds at $\lambda=t$,
with value zero. Indeed, in this case,
\[
\frac{F(z)}{z-t}
=-\frac1t\left(1-\frac{z}{t}\right)^{\beta-1}
=\frac1\beta F'(z).
\]
Thus, the scalar integral equals
\[
\lim_{\varepsilon\downarrow0}
\frac{F(te^{-i\varepsilon})-F(te^{i\varepsilon})}
{2\pi i\beta}=0.
\]
To justify the application of Fubini's theorem, we need an estimate
for the scalar integral. Put $a=|1-\lambda/t|$. For $\lambda\neq t$,
we have
\begin{align*}
I_\beta(\lambda)
&:=\frac1{2\pi}\int_{\Gamma_t}
\frac{|1-z/t|^\beta}{|z-\lambda|}\,|dz|\\
&=\frac1{2\pi}\int_0^{2\pi}
\frac{|1-e^{i\theta}|^\beta}
{|e^{i\theta}-\lambda/t|}\,d\theta.
\end{align*}
For $0<\theta\leq1$, we have
\[
|e^{i\theta}-\lambda/t|
\gtrsim a+|1-e^{i\theta}|
\asymp a+\theta.
\]
Analogous estimates hold near $\theta=2\pi$.
Away from $0$ and $2\pi$, the integrand is uniformly bounded
for all $\lambda\geq0$. It follows that
\[
I_\beta(\lambda)\lesssim_\beta
1+\int_0^1\frac{\theta^\beta}{a+\theta}\,d\theta.
\]
If $a\geq1$, the last integral is bounded by
\[
a^{-1}\int_0^1\theta^\beta\,d\theta=O_\beta(1).
\]
Suppose now that $0<a<1$. Splitting the integral at $\theta=a$,
we obtain the upper bound
\[
a^{-1}\int_0^a\theta^\beta\,d\theta
+\int_a^1\theta^{\beta-1}\,d\theta
=
\frac{a^\beta}{\beta+1}
+\begin{cases}
(1-a^\beta)/\beta,&\beta\neq0,\\
\log(1/a),&\beta=0.
\end{cases}
\]

Combining the above estimates, we obtain, for $0<a<1$,
\begin{equation}\label{eq:scalar-contour-majorant}
I_\beta(\lambda)\leq C_\beta
\begin{cases}
1,&\beta>0,\\
1+\left|\log\left|1-\lambda/t\right|\right|,&\beta=0,\\
|1-\lambda/t|^\beta,&-1<\beta<0.
\end{cases}
\end{equation}
Moreover, for $\beta>0$, $I_\beta$ is finite at $\lambda=t$, since
\[
I_\beta(t)=\frac1{2\pi}\int_0^{2\pi}
|1-e^{i\theta}|^{\beta-1}\,d\theta<\infty.
\]
Thus, for $\beta>0$, $I_\beta(\lambda)$ is uniformly bounded
for all $\lambda\geq0$. Fubini's theorem therefore justifies
the interchange of the contour integral and the spectral integral,
establishing \eqref{eq-contour1} in $L^2$ in this case.

It remains to consider the case $-1<\beta\leq0$.
Then $-1\leq\alpha<0$. For a simple function $f$ supported
on a set of finite measure, define the finite positive measure
\[
\mu_f(A)=\langle E_L(A)f,f\rangle
=\|E_L(A)f\|_2^2.
\]
We first estimate its mass near $t$.
For $0<h<t/2$, by $(\mathrm{R}_{p,q}^{\alpha,\kappa})$,
\begin{align*}
\mu_f([t-h,t+h])
&\leq2h\int_{[0,\infty)}
\frac{h}{(\lambda-t)^2+h^2}\,d\mu_f(\lambda)\\
&=2h\,\Ima\langle(L-t-ih)^{-1}f,f\rangle\\
&\leq C|t+ih|^{\kappa+\alpha}
h^{-\alpha}\|f\|_p\|f\|_{q'}\\
&\leq C_{t,f}h^{-\alpha}\to 0
\end{align*}
as $h\downarrow0$. Thus $\mu_f(\{t\})=0$.

For simple functions $f$ and $g$ supported on sets of finite
measure, define the complex measure
\[
\mu_{f,g}(A)=\langle E_L(A)f,g\rangle.
\]
By the Cauchy--Schwarz inequality,
\[
|\mu_{f,g}|(A)\leq\mu_f(A)^{1/2}\mu_g(A)^{1/2}.
\]
Consequently, $|\mu_{f,g}|(\{t\})=0$ and
\[
|\mu_{f,g}|([0,\infty))\leq\|f\|_2\|g\|_2<\infty.
\]
We next show that the majorant in
\eqref{eq:scalar-contour-majorant} is integrable with respect
to the total variation measure $|\mu_{f,g}|$.
Set $h_0=\min\{t/4,1/4\}$ and
\[
A_j=\{\lambda\geq0:
2^{-j-1}h_0<|\lambda-t|\leq2^{-j}h_0\},
\qquad j\geq0.
\]
Note that
\[
\bigcup_{j=0}^\infty A_j
=\{\lambda\geq0:0<|\lambda-t|\leq h_0\}.
\]
By the preceding estimates,
\[
|\mu_{f,g}|(A_j)
\leq|\mu_{f,g}|([t-2^{-j}h_0,t+2^{-j}h_0])
\leq C_{t,f,g}h_0^{-\alpha}2^{j\alpha}.
\]

Suppose first that $-1<\beta<0$. On $A_j$, we have
\[
a^\beta\lesssim_\beta t^{-\beta}h_0^\beta 2^{-j\beta}.
\]
Hence
\[
\sum_{j=0}^\infty\int_{A_j}
I_\beta(\lambda)\,d|\mu_{f,g}|(\lambda)
\lesssim_{t,\alpha,\beta,f,g}
\sum_{j=0}^\infty2^{-j(\beta-\alpha)}<\infty,
\]
since $\beta>\alpha$.

If $\beta=0$, then on $A_j$ we have
$I_0(\lambda)\lesssim_t 1+j$. It follows that
\[
\sum_{j=0}^\infty\int_{A_j}
I_0(\lambda)\,d|\mu_{f,g}|(\lambda)
\leq C\sum_{j=0}^\infty(1+j)2^{j\alpha}<\infty,
\]
since $\alpha<0$.

On the remaining set $|\lambda-t|>h_0$, the function
$I_\beta(\lambda)$ is uniformly bounded.
Since $|\mu_{f,g}|$ is a finite measure and
$|\mu_{f,g}|(\{t\})=0$, we conclude that
\[
\int_{[0,\infty)}
I_\beta(\lambda)\,d|\mu_{f,g}|(\lambda)<\infty.
\]
Consequently, Fubini's theorem yields
\begin{align*}
\int_{[0,t)}
\left(1-\frac{\lambda}{t}\right)^\beta
\,d\mu_{f,g}(\lambda)
&=-\frac1{2\pi i}\int_{\Gamma_t}
\left(1-\frac zt\right)^\beta
\left(\int_{[0,\infty)}
\frac{d\mu_{f,g}(\lambda)}{\lambda-z}\right)\,dz\\
&=-\frac1{2\pi i}\int_{\Gamma_t}
\left(1-\frac zt\right)^\beta
\langle(L-z)^{-1}f,g\rangle\,dz.
\end{align*}
This establishes \eqref{eq-contour1} in the sense of
bilinear forms also for $-1<\beta\leq0$.

We now use \eqref{eq-contour1} to complete the proof of
the converse implication. For $z=te^{i\theta}$, we have
$d(z)=t|\sin\theta|$ if $\cos\theta\geq0$, and $d(z)=t$
otherwise. Thus
\[
d(z)\asymp t|1-e^{i\theta}|.
\]
Using the resolvent estimate $(\mathrm{R}_{p,q}^{\alpha,\kappa})$,
we obtain
\[
|\langle B_t^\beta(L)f,g\rangle|
\leq Ct^\kappa\|f\|_p\|g\|_{q'}
\int_0^{2\pi}|1-e^{i\theta}|^{\beta-\alpha-1}\,d\theta.
\]
Near $\theta=0$, the integrand is comparable to
$\theta^{\beta-\alpha-1}$ and is therefore integrable
since $\beta>\alpha$. The same argument applies near
$\theta=2\pi$, while away from these endpoints the integrand
is uniformly bounded. Consequently,
\[
|\langle B_t^\beta(L)f,g\rangle|
\leq Ct^\kappa\|f\|_p\|g\|_{q'}.
\]
The estimate \eqref{BR-pq} now follows by duality and density.
\end{proof}

\begin{corollary}\label{cor:diagonal-almost}
Let $1<p<\infty$. For every $\beta>-1$,
$(\mathrm{BR}_p^\beta)$ implies $(\mathrm{R}_p^\beta)$.
Conversely, if $\alpha\geq-1$, then $(\mathrm{R}_p^\alpha)$ implies
$(\mathrm{BR}_p^\beta)$ for every $\beta>\alpha$.
\end{corollary}

\begin{proof}
Take $q=p$ and $\kappa=0$ in Theorem~\ref{thm:almost}.
\end{proof}

\begin{remark}\label{rem:order-monotonicity}
The monotonicity of Bochner--Riesz estimates in the summability
order follows directly from the classical averaging identity
\[
B_R^{\beta+\varepsilon}(L)
=\frac{\Gamma(\beta+\varepsilon+1)}
{\Gamma(\beta+1)\Gamma(\varepsilon)}
\int_0^1 u^\beta(1-u)^{\varepsilon-1}
B_{uR}^\beta(L)\,du,
\]
valid for $\beta>-1$ and $\varepsilon>0$.
In particular, for $\kappa\geq0$,
$(\mathrm{BR}_{p,q}^{\beta,\kappa})$ implies
$(\mathrm{BR}_{p,q}^{\beta+\varepsilon,\kappa})$.
\end{remark}

\begin{remark}\label{rem:uniform-sobolev}
Let $n\geq3$. The uniform Sobolev inequality of Kenig, Ruiz
and Sogge~\cite{KRS} gives
\[
\|(\Delta-z)^{-1}\|_
{L^{2n/(n+2)}\to L^{2n/(n-2)}}\leq C,
\qquad z\notin[0,\infty).
\]
Interpolating this estimate with
$\|(\Delta-z)^{-1}\|_{2\to2}=d(z)^{-1}$, we obtain
\[
\|(\Delta-z)^{-1}\|_{p\to p'}
\lesssim_p d(z)^{\kappa-1},
\qquad
\kappa=n\left(\frac1p-\frac12\right),
\qquad
\frac{2n}{n+2}\leq p\leq2.
\]
This is precisely $(\mathrm{R}_{p,p'}^{-\kappa,\kappa})$.
Hence, by Theorem~\ref{thm:almost},
\[
\|B_R^\beta(\Delta)\|_{p\to p'}
\lesssim_{\beta,p} R^\kappa,
\qquad R>0,\quad
\beta>-n\left(\frac1p-\frac12\right).
\]
In particular, for each $-1<\beta<0$, we recover negative-order
Bochner--Riesz estimates in the range
\[
\frac{2n}{n+2}\leq p<\frac{2n}{n-2\beta};
\]
see also Bak, McMichael and Oberlin~\cite[Theorem~3]{BMcMO}.
\end{remark}

\begin{remark}\label{rem:kwon-lee}
Let $L=\Delta$ on $\mathbb R^n$, $n\geq3$, and set
$\kappa=\frac n2(1/p-1/q)$, where $1<p,q<\infty$ and
$0\leq\kappa<1$.
Let $\gamma_{p,q}$ be defined as in Kwon and
Lee~\cite[(1.8)]{KwonLee}.
In the strong-type range of their resolvent
estimates~\cite[Theorem~1.4]{KwonLee},
Theorem~\ref{thm:almost} yields \eqref{BR-pq} for every
$\beta>\gamma_{p,q}-1$.
For $-1<\beta<0$, this condition is equivalent to
\[
\frac1p-\frac1q>\frac{-2\beta}{n+1},
\qquad
\frac np>\frac{n-1}{2}-\beta,
\qquad
\frac nq<\frac{n+1}{2}+\beta.
\]
Thus, within this range, we recover the negative-order
Bochner--Riesz estimates of Kwon and Lee away from the
critical gap line $1/p-1/q=-2\beta/(n+1)$.

Conversely, whenever the Bochner--Riesz estimates of Kwon and
Lee~\cite[Theorem~2.13]{KwonLee} hold on this critical gap line,
Theorem~\ref{thm:almost} yields the sharp resolvent estimate
\eqref{R-pq}, since $\gamma_{p,q}=1+\beta$.
Varying $\beta$ and interpolating with the $L^2$ spectral
bound, we recover the interior of their central region
$\widetilde{\mathcal R}_2$.
This recovers part of their sharp resolvent theorem, while
the side regions and weak-type boundary estimates require
additional arguments.
\end{remark}

\begin{proposition}\label{KLe}
Let $L=\Delta$ on $\mathbb R^n$.
\begin{itemize}
    \item If $n=2$ and $1\leq p<4/3$, then
    $(\mathrm{R}_p^\beta)$ holds for
    $\beta=2|1/p-1/2|-1/2$.

    \item If $n\geq3$ and $1\leq p<p_*'$,
    then $(\mathrm{R}_p^\beta)$ holds for
    $\beta=n|1/p-1/2|-1/2$.
\end{itemize}
Here $p_*'$ is the H\"older conjugate of the exponent $p_*$
defined by Kwon and Lee~\cite[(1.15)]{KwonLee}, namely,
\[
p_*=
\begin{cases}
    \dfrac{2(3n+1)}{3(n-1)}, & n \text{ is odd},\\[6pt]
    \dfrac{2(3n+2)}{3n-2}, & n \text{ is even}.
\end{cases}
\]
\end{proposition}

\begin{proof}
Both assertions follow from the resolvent estimates of
Kwon and Lee~\cite[Theorem~1.4]{KwonLee}.
\end{proof}

\begin{remark}\label{rem:endpoint}
The planar case of Proposition~\ref{KLe}, combined with
Theorem~\ref{thm:almost}, duality and interpolation, recovers
the classical Bochner--Riesz theorem of Carleson and
Sj\"olin~\cite{CS}.
For each $p$ in the range of Proposition~\ref{KLe},
the resolvent estimate holds at the critical order, whereas
the corresponding strong-type Bochner--Riesz estimate fails
at that order.

For $n\geq3$, it is natural to conjecture that
$(\mathrm{R}_p^\beta)$ holds for every
\[
1\leq p<\frac{2n}{n+1},
\qquad
\beta=n\left|\frac1p-\frac12\right|-\frac12.
\]
These critical-order resolvent estimates would provide an
endpoint refinement of the usual Bochner--Riesz bounds.
They do not follow directly from Theorem~\ref{thm:almost},
since the equivalence established there does not extend
to the critical order in general.

Nevertheless, Lemma~\ref{lem:critical} below derives the
critical-order resolvent estimates in the exterior range
from the Bochner--Riesz conjecture by applying Tao's
weak-type endpoint theorem at nearby exponents.
In particular, the three-dimensional Bochner--Riesz estimate
stated in~\cite{OpenAI_BR3} would yield these diagonal
resolvent bounds for $1<p<3/2$ and, by duality, for
$3<p<\infty$.
The corresponding radial estimates are established in
Theorem~\ref{thm:bessel}.
\end{remark}

\section{A resolvent analogue of Fefferman's theorem}
\label{sec:failure}

In this section, we study the Laplace operator $\Delta$ on
$\mathbb R^n$.

Theorem~\ref{thm:almost} establishes an almost equivalence between
Bochner--Riesz summability and resolvent estimates, but the converse
implication does not extend to the critical order in general.
It is therefore not clear whether Fefferman's ball multiplier
obstruction has a counterpart for the resolvent.
We show that this is indeed the case: for the Euclidean Laplacian,
$(\mathrm{BR}_p^0)$ and $(\mathrm{R}_p^0)$ are equivalent.
In the next section, we establish a resolvent analogue of Herz's
positive result in the radial setting.

For $1\leq p<\infty$, let $M_p(\mathbb R^n)$ denote the space
of bounded measurable symbols $m$ for which the operator $T_m$,
initially defined on Schwartz functions by
\[
T_m f=(m\widehat f)^{\vee},
\]
extends to a bounded operator on $L^p(\mathbb R^n)$.
Here $^{\vee}$ denotes the inverse Fourier transform.
We equip this space with the norm
\[
\|m\|_{M_p(\mathbb R^n)}
=\|T_m\|_{L^p(\mathbb R^n)\to L^p(\mathbb R^n)}
=\sup_{0\neq f\in\mathcal S(\mathbb R^n)}
\frac{\|(m\widehat f)^{\vee}\|_p}{\|f\|_p}.
\]
We write $M_p$ when the underlying dimension is clear.
For $p=\infty$, we define $T_m$ by duality as the adjoint
of $T_{\overline m}$ on $L^1$.
We shall use the following two properties of Fourier multipliers.

\begin{lemma}[de Leeuw's restriction theorem]\label{lem:1}
Let $1<p<\infty$ and $n>k$.
Suppose that $m\in M_p(\mathbb R^n)$ is continuous at every
point of $\mathbb R^k\times\{0\}$ as a function on $\mathbb R^n$.
Define
\[
m_0(\xi)=m(\xi,0),\qquad \xi\in\mathbb R^k.
\]
Then $m_0\in M_p(\mathbb R^k)$, and
\[
\|m_0\|_{M_p(\mathbb R^k)}
\leq
\|m\|_{M_p(\mathbb R^n)}.
\]
\end{lemma}

\begin{proof}
See \cite{deLee}.
\end{proof}

\begin{lemma}[Affine invariance]\label{lem:2}
Let $1<p<\infty$, let $A$ be an invertible real $k\times k$ matrix,
and let $b\in\mathbb R^k$. If $m\in M_p(\mathbb R^k)$, then
the multiplier
\[
m_{A,b}(\xi)=m(A\xi+b)
\]
belongs to $M_p(\mathbb R^k)$, and
\[
\|m_{A,b}\|_{M_p(\mathbb R^k)}
=\|m\|_{M_p(\mathbb R^k)}.
\]
\end{lemma}

\begin{theorem}Kenig--Tomas theorem, {\cite[Theorem~A]{KT}}]
\label{KT}
Let $\phi\in L^q(\mathbb R)\cap L^\infty(\mathbb R)$
for some $q>0$, with $\phi\not\equiv0$.
Then, for $1<p<\infty$, the function
\[
m(\xi_1,\xi_2)=\phi(\xi_2-\xi_1^2)
\]
is an $L^p(\mathbb R^2)$ Fourier multiplier if and only if $p=2$.
\end{theorem}

We are now in a position to prove Theorem~\ref{thm:B}.

\begin{theorem}\label{thm2}
Let $n\geq2$ and $1<p<\infty$. Then
\[
\sup_{z\notin[0,\infty)}
d(z)\|(\Delta-z)^{-1}\|_{L^p(\mathbb R^n)\to L^p(\mathbb R^n)}
<\infty
\quad\Longleftrightarrow\quad p=2.
\]
For $p=2$, the normalised resolvent norm equals $1$ for every
$z\notin[0,\infty)$. For $p\neq2$,
\[
\lim_{\substack{z\notin[0,\infty)\\d(z)/|z|\to0}}
d(z)\|(\Delta-z)^{-1}\|_{p\to p}=\infty.
\]
\end{theorem}

\begin{proof}
For $p=2$, the spectral theorem gives
\[
\|(\Delta-z)^{-1}\|_{2\to2}
=\sup_{\lambda\geq0}\frac1{|\lambda-z|}
=\frac1{d(z)}.
\]
For $t>0$, the operator $U_tf(x)=t^{n/p}f(tx)$ is an
isometry on $L^p(\mathbb R^n)$, and
\[
U_t^{-1}\Delta U_t=t^2\Delta,
\qquad
U_t^{-1}(\Delta-z)^{-1}U_t
=t^{-2}(\Delta-z/t^2)^{-1}.
\]
Moreover, complex conjugation gives equality of the resolvent
norms at $z$ and $\overline z$.
Consequently, for $z=a+ib$ with $a>0$, setting
$\varepsilon=|b|/a$ and $t=\sqrt a$ yields
\[
d(z)\|(\Delta-z)^{-1}\|_{p\to p}
=\varepsilon\|(\Delta-1-i\varepsilon)^{-1}\|_{p\to p},
\qquad
\frac{d(z)}{|z|}
=\frac{\varepsilon}{\sqrt{1+\varepsilon^2}}.
\]
If $\Rea z\leq0$, then $d(z)/|z|=1$.
Thus, the limit $d(z)/|z|\to0$ reduces to
$\varepsilon\downarrow0$ in the preceding identity.

Fix $p\neq2$ and suppose, for a contradiction, that the claimed
divergence fails. Then there exists a sequence
$\varepsilon_j\downarrow0$ such that
\[
\varepsilon_j\|(\Delta-1-i\varepsilon_j)^{-1}\|_{p\to p}
\leq C
\qquad\text{for every }j.
\]
Along this sequence, the multipliers
\[
m_\varepsilon(\xi)=
\frac{\varepsilon}{|\xi|^2-1-i\varepsilon},
\qquad \xi\in\mathbb R^n,
\]
are uniformly bounded in $M_p(\mathbb R^n)$.
All limits below are taken along $\varepsilon=\varepsilon_j$.

By Lemma~\ref{lem:1} when $n>2$, and directly when $n=2$,
the restricted multipliers
\[
m_\varepsilon(\xi_1,\xi_2)
=\frac{\varepsilon}{\xi_1^2+\xi_2^2-1-i\varepsilon}
\]
are uniformly bounded in $M_p(\mathbb R^2)$.
We now make the affine change of variables
\[
\xi_1=\sqrt{\varepsilon}\,u,
\qquad
\xi_2=1+\frac{\varepsilon v}{2}.
\]
It follows from Lemma~\ref{lem:2} that the multipliers
\[
\widetilde m_\varepsilon(u,v)
=m_\varepsilon\left(\sqrt{\varepsilon}\,u,
1+\frac{\varepsilon v}{2}\right)
\]
are also uniformly bounded in $M_p(\mathbb R^2)$.
A direct calculation gives
\[
\begin{aligned}
\widetilde m_\varepsilon(u,v)
&=
\frac{\varepsilon}
{\varepsilon u^2+\left(1+\frac{\varepsilon v}{2}\right)^2
-1-i\varepsilon}\\
&=
\frac{1}{u^2+v+\frac{\varepsilon v^2}{4}-i}.
\end{aligned}
\]
Hence
\[
\widetilde m_\varepsilon(u,v)
\to
m_0(u,v):=\frac{1}{u^2+v-i}
\]
pointwise as $\varepsilon\downarrow0$.

We claim that $m_0\in M_p(\mathbb R^2)$.
Indeed, let $f,g\in\mathcal S(\mathbb R^2)$.
By the uniform boundedness of $T_{\widetilde m_\varepsilon}$
on $L^p(\mathbb R^2)$, we have
\[
|\langle T_{\widetilde m_\varepsilon}f,g\rangle|
\leq C\|f\|_p\|g\|_{p'}.
\]
On the other hand, Plancherel's theorem gives
\[
\langle T_{\widetilde m_\varepsilon}f,g\rangle
=
\int_{\mathbb R^2}
\widetilde m_\varepsilon(\xi)
\widehat f(\xi)\overline{\widehat g(\xi)}\,d\xi.
\]
Since $|\widetilde m_\varepsilon|\leq1$ and
$\widehat f\,\overline{\widehat g}\in L^1(\mathbb R^2)$,
the dominated convergence theorem yields
\[
\langle T_{\widetilde m_\varepsilon}f,g\rangle
\to
\int_{\mathbb R^2}
m_0(\xi)\widehat f(\xi)\overline{\widehat g(\xi)}\,d\xi
=
\langle T_{m_0}f,g\rangle.
\]
Passing to the limit in the preceding bound, we obtain
\[
|\langle T_{m_0}f,g\rangle|
\leq C\|f\|_p\|g\|_{p'}.
\]
Hence, by duality and density, $T_{m_0}$ extends to a bounded
operator on $L^p(\mathbb R^2)$.

Finally, applying Lemma~\ref{lem:2} to the change of variables
$v\mapsto-v$, we conclude that $(u^2-v-i)^{-1}$ is an
$L^p(\mathbb R^2)$ Fourier multiplier.
However,
\[
\frac{1}{u^2-v-i}=\phi(v-u^2),
\qquad
\phi(t)=-\frac{1}{t+i}.
\]
Since $\phi\not\equiv0$ and
$\phi\in L^2(\mathbb R)\cap L^\infty(\mathbb R)$,
Theorem~\ref{KT} implies that $\phi(v-u^2)$ is an
$L^p(\mathbb R^2)$ Fourier multiplier if and only if $p=2$.
This contradicts our assumption that $p\neq2$ and completes
the proof.
\end{proof}

\begin{remark}\label{rem:mechanism}
The blow-up argument in the proof of Theorem~\ref{thm2}
retains a quadratic term in the tangential direction and
produces the parabolic multiplier excluded by the theorem
of Kenig and Tomas~\cite{KT}. Their obstruction relies on
Fefferman's Kakeya construction~\cite{Feff}.
In dimension one, the corresponding limiting multiplier
is $(v-i)^{-1}$, whose inverse Fourier transform is integrable.
Thus, the same obstruction is absent in dimension one.
\end{remark}

\section{Herz-type resolvent estimates for the Bessel operator}
\label{sec:bessel}

Let $d\geq1$, $d\mu_d(r)=r^{d-1}\,dr$, and $\nu=d/2-1$.
We consider the non-negative self-adjoint realisation of the
Bessel operator
\[
\mathcal L_d=-\partial_r^2-\frac{d-1}{r}\partial_r
\]
on $L^2((0,\infty),\mu_d)$ defined by the Hankel transform
\[
\mathcal H_d f(\rho)
=\int_0^\infty f(r)(r\rho)^{-\nu}J_\nu(r\rho)\,d\mu_d(r).
\]
More precisely, $\mathcal H_d$ is a unitary involution on
$L^2((0,\infty),\mu_d)$, and
\[
\mathcal L_d=\mathcal H_d^{-1}M_{\rho^2}\mathcal H_d,
\]
where $M_{\rho^2}$ denotes multiplication by $\rho^2$.

The following theorem establishes a resolvent analogue of Herz's
theorem, together with sharp estimates at and beyond the endpoints
of the Herz range.

\begin{theorem}\label{thm:bessel}
Let $d\geq1$ and $1<p<\infty$. Then
\begin{equation}\label{eq:bessel-iff}
\sup_{z\notin[0,\infty)}d(z)\|(\mathcal L_d-z)^{-1}\|_{p\to p}<\infty
\quad\Longleftrightarrow\quad
\left|\frac1p-\frac12\right|<\frac1{2d}.
\end{equation}
In this open range,
\begin{equation}\label{eq:bessel-sharp}
d(z)^{-1}\leq\|(\mathcal L_d-z)^{-1}\|_{p\to p}
\leq C_{d,p}d(z)^{-1},
\qquad z\notin[0,\infty).
\end{equation}
For $p=2$, the resolvent norm is exactly $d(z)^{-1}$.

Moreover, if $d>1$, set $p_-=2d/(d+1)$ and
$p_+=2d/(d-1)$. Then, for sufficiently small $\varepsilon>0$,
at both endpoints we have
\begin{equation}\label{eq:bessel-endpoints}
\varepsilon\|(\mathcal L_d-1-i\varepsilon)^{-1}\|_{p_\pm\to p_\pm}
\asymp_d\bigl(\log(1/\varepsilon)\bigr)^{(d-1)/(2d)}.
\end{equation}
For $1<p<p_-$ or $p_+<p<\infty$,
\begin{equation}\label{eq:bessel-outside}
\varepsilon\|(\mathcal L_d-1-i\varepsilon)^{-1}\|_{p\to p}
\asymp_{d,p}\varepsilon^{1/2-d|1/p-1/2|}.
\end{equation}
All operator norms are taken on $L^p((0,\infty),\mu_d)$.
\end{theorem}

\begin{proof}
\emph{Uniform resolvent bounds in the Herz range.}
Herz's Hankel multiplier theorem~\cite[Theorem~5]{Herz},
with parameter $\gamma=\nu$ and summability order zero, gives
\[
M_{d,p}:=\sup_{t>0}\|E_{\mathcal L_d}([0,t))\|_{p\to p}<\infty
\]
if and only if $|1/p-1/2|<1/(2d)$.
The assumption $\gamma\geq-1/2$ in Herz's theorem corresponds
precisely to $d\geq1$.

The integral representation \eqref{eq:R-BR} with $\beta=0$ gives
\[
(\mathcal L_d-z)^{-1}
=\int_0^\infty\frac{E_{\mathcal L_d}([0,t))}{(t-z)^2}\,dt
\]
in the sense of weak $L^2$ pairings.
Hence, by duality and density,
\[
\|(\mathcal L_d-z)^{-1}\|_{p\to p}
\leq M_{d,p}\int_0^\infty\frac{dt}{|t-z|^2}
\leq\frac{\pi M_{d,p}}{d(z)},
\]
where the last inequality follows from the same calculation
as in the proof of Theorem~\ref{thm:almost}.
This proves the upper bound in \eqref{eq:bessel-sharp}.

We next establish the sharpness of this bound.
Fix $\lambda=k_0^2$ with $k_0\geq0$, choose a non-zero
$\chi\in C_c^\infty((1,2))$, and set
$f_R(r)=\chi(r/R)e^{ik_0r}$.
Direct differentiation gives
\[
\frac{\|(\mathcal L_d-\lambda)f_R\|_p}{\|f_R\|_p}
\leq C_{d,p,\chi}(k_0R^{-1}+R^{-2})
\to0
\qquad\text{as }R\to\infty.
\]
Since $(\mathcal L_d-z)^{-1}(\mathcal L_d-z)f_R=f_R$,
we obtain
\[
1\leq\|(\mathcal L_d-z)^{-1}\|_{p\to p}
\left(
|\lambda-z|+
\frac{\|(\mathcal L_d-\lambda)f_R\|_p}{\|f_R\|_p}
\right).
\]
Letting $R\to\infty$, we conclude that
\[
\|(\mathcal L_d-z)^{-1}\|_{p\to p}
\geq\sup_{\lambda\geq0}\frac1{|\lambda-z|}
=\frac1{d(z)}.
\]
This proves the lower bound in \eqref{eq:bessel-sharp}.
For $p=2$, equality follows from the spectral theorem.

\smallskip
\noindent
\emph{The Green kernel.}
Let $G_{k^2}(r,s)$ denote the integral kernel of the resolvent
$(\mathcal L_d-k^2)^{-1}$.
For $d=1$, the open Herz range contains every $1<p<\infty$,
so we may assume that $d>1$.
Put $b=(d-1)/2=\nu+1/2$ and
\[
k=\alpha+i\beta=\sqrt{1+i\varepsilon},
\qquad
\alpha,\beta>0,\qquad \delta=\varepsilon^{-1}.
\]
For sufficiently small $\varepsilon>0$, we have
$1\leq\alpha\leq2$ and $2\alpha\beta=\varepsilon$,
so that $\beta\asymp\delta^{-1}$.

The Green kernel, with respect to the measure $d\mu_d(s)$, is
given by
\begin{equation}\label{eq:bessel-green}
G_{k^2}(r,s)=\frac{i\pi}{2}(rs)^{-\nu}
J_\nu(k\min(r,s))H_\nu^{(1)}(k\max(r,s)).
\end{equation}
Here $H_\nu^{(1)}$ denotes the outgoing Hankel function.
Indeed, $r^{-\nu}J_\nu(kr)$ is the regular solution at zero,
whereas $r^{-\nu}H_\nu^{(1)}(kr)$ is square integrable at
infinity with respect to $\mu_d$.
The identity
\[
W(J_\nu,H_\nu^{(1)})(w)=\frac{2i}{\pi w}
\]
(see \cite[Section~10.5]{DLMF}) shows that their weighted
Wronskian is $2i/\pi$. Thus, the normalising factor $i\pi/2$
ensures that the jump of $-r^{d-1}\partial_rG_{k^2}(r,s)$
across $r=s$ is equal to $1$.
The boundary conditions therefore identify \eqref{eq:bessel-green}
as the kernel of the $L^2$ resolvent.

\smallskip
\noindent
\emph{Quantitative upper bounds.}
By duality and complex conjugation, it suffices to consider
$1<p\leq p_-$. The small-argument estimates and large-argument
expansions of the Bessel and Hankel functions
\cite[Sections~10.7 and 10.17]{DLMF} give, uniformly for
sufficiently small $\varepsilon>0$,
\begin{equation}\label{eq:bessel-kernel-upper}
\begin{aligned}
|G_{k^2}(r,s)|&\leq C_d(rs)^{-b}e^{-c|r-s|/\delta},
&&r,s\geq1,\\
|G_{k^2}(r,s)|&\leq C_dr^{-b}e^{-cr/\delta},
&&r\geq1>s.
\end{aligned}
\end{equation}
By symmetry, the second estimate also holds with $r$ and $s$
interchanged.
For $r,s\leq1$, the same estimates give
\[
|G_{k^2}(r,s)|\leq C_d
\begin{cases}
1,&1<d<2,\\
1+|\log\max(r,s)|,&d=2,\\
\max(r,s)^{2-d},&d>2.
\end{cases}
\]
Both Schur integrals over $(0,1)$, with respect to $\mu_d$,
are uniformly bounded in $\varepsilon$.

First consider the region $r,s\geq1$ with $r\leq2s$.
The isometry $f(r)\mapsto r^{(d-1)/p}f(r)$ from
$L^p(\mu_d)$ to $L^p(dr)$ transforms the kernel into one
bounded in absolute value by
\[
C_d\left(\frac{r}{s}\right)^{2b/p-b}
e^{-c|r-s|/\delta}
\leq C_{d,p}e^{-c|r-s|/\delta},
\]
since $p\leq p_-<2$.
Young's inequality therefore gives an operator norm
bounded by $C_{d,p}\delta$.

Next, consider the region $r>2s\geq2$.
Since $r-s\geq(r+s)/3$, after decreasing $c>0$ if necessary,
the first bound in \eqref{eq:bessel-kernel-upper} is dominated
by the rank-one kernel $C_dw_\delta(r)w_\delta(s)$, where
\[
w_\delta(r)=r^{-b}e^{-cr/\delta},\qquad r\geq1.
\]
The corresponding rank-one operator has norm
\[
C_d\|w_\delta\|_{L^p([1,\infty),\mu_d)}
\|w_\delta\|_{L^{p'}([1,\infty),\mu_d)}.
\]
Direct integration gives
\[
\begin{aligned}
\|w_\delta\|_{L^p([1,\infty),\mu_d)}
&\leq C_{d,p}\delta^{d/p-b},\\
\|w_\delta\|_{L^{p'}([1,\infty),\mu_d)}
&\leq C_{d,p}
\begin{cases}
(\log(e\delta))^{1/p_+},&p=p_-,\\
1,&1<p<p_-.
\end{cases}
\end{aligned}
\]
Indeed, the integrand defining the $p'$-th power of the
second norm is
\[
r^{d-1-bp'}e^{-cp'r/\delta}.
\]
For $p=p_-$, we have $bp'=bp_+=d$, so the integral over
$[1,\delta]$ is comparable to $\log\delta$, while the
integral over $[\delta,\infty)$ is uniformly bounded.
For $p<p_-$, we have $bp'>d$, and hence the integral is
bounded independently of $\delta$.
The first estimate follows by the change of variables
$r=\delta u$, since $d-bp>0$.

By \eqref{eq:bessel-kernel-upper}, the kernels on the two
mixed regions $r\geq1>s$ and $s\geq1>r$ are also dominated
by rank-one kernels.
The corresponding operator norms are bounded by
\[
C_{d,p}\|w_\delta\|_{L^p([1,\infty),\mu_d)}
\quad\text{and}\quad
C_{d,p}\|w_\delta\|_{L^{p'}([1,\infty),\mu_d)},
\]
respectively.

Combining the estimates for all these regions, we obtain
\begin{equation}\label{eq:bessel-upper-epsilon}
\|(\mathcal L_d-1-i\varepsilon)^{-1}\|_{p\to p}
\leq C_{d,p}
\begin{cases}
\delta(\log(e\delta))^{1/p_+},&p=p_-,\\
\delta^{d/p-b},&1<p<p_-.
\end{cases}
\end{equation}
Here we have used the fact that $d/p_--b=1$, while
$d/p-b>1$ for $p<p_-$, so that the contributions from
the remaining regions are also bounded by the right-hand side.

Initially, these estimates hold for bounded compactly
supported functions. By density, they extend to $L^p(\mu_d)$,
with the resulting operators agreeing with the $L^2$ resolvent
on $L^p(\mu_d)\cap L^2(\mu_d)$.
Multiplying \eqref{eq:bessel-upper-epsilon} by
$\varepsilon=\delta^{-1}$ proves the upper bounds in
\eqref{eq:bessel-endpoints} and \eqref{eq:bessel-outside}
for $1<p\leq p_-$.

\medskip
\noindent
\emph{Quantitative lower bounds.}
Fix a sufficiently large $s_0$, independent of $\varepsilon$,
and take $\varepsilon$ sufficiently small that $\delta>20s_0$.
On the rectangle $J\times I$, where
\[
I=[s_0,\delta/10],\qquad J=[\delta,2\delta],
\]
the Green kernel is exactly of rank one:
\[
G_{k^2}(r,s)=\frac{i\pi}{2}D_k(r)A_k(s),
\qquad
A_k(s)=s^{-\nu}J_\nu(ks),\quad
D_k(r)=r^{-\nu}H_\nu^{(1)}(kr).
\]
The norm of the corresponding rank-one operator is
$\pi/2$ times the product of the norms of its two factors.
Hence
\begin{equation}\label{eq:bessel-block}
\|(\mathcal L_d-1-i\varepsilon)^{-1}\|_{p\to p}
\geq \frac{\pi}{2}
\|D_k\|_{L^p(J,\mu_d)}
\|A_k\|_{L^{p'}(I,\mu_d)}.
\end{equation}
Write $\omega_\nu=\pi\nu/2+\pi/4$.
The standard large-argument expansions
\cite[Section~10.17]{DLMF} give
\[
\begin{aligned}
D_k(r)&=\left(\frac2{\pi k}\right)^{1/2}
r^{-b}e^{i(kr-\omega_\nu)}(1+O(r^{-1})),\\
A_k(s)&=\left(\frac2{\pi k}\right)^{1/2}
s^{-b}\cos(ks-\omega_\nu)+O(s^{-b-1}e^{\beta s}).
\end{aligned}
\]
The error estimates are uniform for $k$ near $1$ in the
upper half-plane.
Since $\beta\delta=1/(2\alpha)$, the exponential damping
factor $e^{-\beta r}$ is bounded below uniformly on $J$.
Therefore,
\begin{equation}\label{eq:bessel-output-factor}
\|D_k\|_{L^p(J,\mu_d)}
\geq c_{d,p}\delta^{d/p-b}.
\end{equation}

For $1<p<p_-$, the interval $I$ contains a fixed subinterval
on which $J_\nu$ is not identically zero.
By continuity as $k\to1$,
\[
\|A_k\|_{L^{p'}(I,\mu_d)}\geq c_{d,p}>0.
\]
Combining \eqref{eq:bessel-block} and
\eqref{eq:bessel-output-factor}, we obtain
\[
\varepsilon\|(\mathcal L_d-1-i\varepsilon)^{-1}\|_{p\to p}
\geq c_{d,p}\varepsilon\delta^{d/p-b}
=c_{d,p}\varepsilon^{(d+1)/2-d/p}.
\]
Together with \eqref{eq:bessel-upper-epsilon}, this proves
\eqref{eq:bessel-outside} for $1<p<p_-$.

At the endpoint $p=p_-$, we have $p'=p_+$ and $bp_+=d$.
Since $\beta s\leq1/20$ on $I$ and
\[
|\cos(x+iy)|^2=\cos^2x+\sinh^2y,
\]
choosing $s_0$ sufficiently large in the preceding expansion
gives
\[
|A_k(s)|\geq c_ds^{-b}
\quad\text{whenever }s\in I,\quad
|\cos(\alpha s-\omega_\nu)|\geq1/2.
\]
The set on which this inequality holds occupies a fixed
positive proportion of each period of length $\pi/\alpha$.
Since these period lengths are uniformly bounded above and
below, summing over the complete periods contained in $I$
gives
\[
\|A_k\|_{L^{p_+}(I,\mu_d)}^{p_+}
\geq c_d\int_{\substack{s\in I\\
|\cos(\alpha s-\omega_\nu)|\geq1/2}}\frac{ds}{s}
\geq c_d\log\delta.
\]
Here we have used the fact that $bp_+=d$.
Since $d/p_--b=1$, combining \eqref{eq:bessel-block} and
\eqref{eq:bessel-output-factor} yields
\[
\varepsilon\|(\mathcal L_d-1-i\varepsilon)^{-1}\|_{p_-\to p_-}
\geq c_d\varepsilon\delta(\log\delta)^{1/p_+}
=c_d\bigl(\log(1/\varepsilon)\bigr)^{(d-1)/(2d)}.
\]
Together with \eqref{eq:bessel-upper-epsilon}, this proves
\eqref{eq:bessel-endpoints} at $p=p_-$.

Finally, self-adjointness and complex conjugation give
\[
\|(\mathcal L_d-1-i\varepsilon)^{-1}\|_{p\to p}
=\|(\mathcal L_d-1+i\varepsilon)^{-1}\|_{p'\to p'}
=\|(\mathcal L_d-1-i\varepsilon)^{-1}\|_{p'\to p'}.
\]
Since $p_-'=p_+$, duality gives
\eqref{eq:bessel-endpoints} at $p=p_+$ and
\eqref{eq:bessel-outside} for $p_+<p<\infty$.
The normalised resolvent norm thus diverges as
$\varepsilon\downarrow0$ for every $p$ outside the open
Herz range. This establishes necessity in
\eqref{eq:bessel-iff} and completes the proof.
\end{proof}

\begin{proposition}\label{prop1111}
Let $d\geq1$ and $1<p<\infty$. In the exterior range
$|1/p-1/2|>1/(2d)$, set
\[
\beta_c=d|1/p-1/2|-1/2.
\]
Then the operator $\mathcal L_d$ satisfies
$(\mathrm{BR}_p^\beta)$ if and only if $\beta>\beta_c$.
In particular, $(\mathrm{BR}_p^{\beta_c})$ fails, whereas
$(\mathrm{R}_p^{\beta_c})$ holds.
This provides another example of the endpoint discrepancy
between Bochner--Riesz and resolvent estimates.
\end{proposition}

\begin{proof}
The assertion concerning Bochner--Riesz estimates follows
from \cite[Proposition~6.1]{CHSY}.
The critical resolvent estimate $(\mathrm{R}_p^{\beta_c})$
follows from Theorem~\ref{thm:bessel} by scaling and complex
conjugation near the positive real axis.
Away from this axis, it follows from Theorem~\ref{thm:almost}
applied at any summability order $\beta>\beta_c$.
\end{proof}

\section{Sharp logarithmic resolvent growth in the plane}
\label{sec:planar}

In this section, we consider the Euclidean Laplacian $\Delta$
on $\mathbb R^2$. Recall that
\[
\sigma_p=\left|\frac1p-\frac12\right|,
\qquad
\ell(\delta)=\log\frac e\delta,\quad 0<\delta\leq1.
\]
Throughout this section, we write $M_p=M_p(\mathbb R^2)$.
For a function $u$ of one real variable, we have
\[
\left\|u\!\left(\frac{|\cdot|^2-1}{\delta}\right)\right\|_{M_p}
=
\left\|u\!\left(\frac{\Delta-1}{\delta}\right)\right\|_{p\to p}.
\]

The upper bound in the following lemma is a consequence of
C\'ordoba's single-annulus estimate~\cite{Cordoba}, in the
uniform-profile form established by Carbery and
Seeger~\cite[Theorem~1.2, $N=1$]{CarbSee}.
For the lower bound, we use the quantitative annular estimates
of Beltr\'an, Carbery, Roncal and Seeger~\cite[Lemma~2.3]{BCRS};
see also Carbery and Seeger~\cite[(1.3)]{CarbSee}.

\begin{lemma}\label{lem:annulus-log}
Let $4/3\leq p\leq4$. There is a constant $C_p>0$ such that
\begin{equation}\label{eq:annulus-uniform}
\left\|u\!\left(\frac{|\cdot|^2-1}{\delta}\right)\right\|_{M_p}
\leq C_p\|u\|_{C^3}\ell(\delta)^{\sigma_p},
\quad u\in C_c^\infty((-4,4)),\quad 0<\delta\leq10^{-3}.
\end{equation}
Here $\|u\|_{C^3}=\max_{0\leq j\leq3}\|u^{(j)}\|_\infty$.

Fix a non-negative $\chi\in C_c^\infty((-1,1))$ equal to $1$
near zero. Then there is a constant $c_{p,\chi}>0$ such that,
for all sufficiently large integers $j$,
\begin{equation}\label{eq:annulus-lower}
\left\|\chi\!\left(\frac{|\cdot|^2-1}{2^{-j}}\right)\right\|_{M_p}
\geq c_{p,\chi}\ell(2^{-j})^{\sigma_p}.
\end{equation}
\end{lemma}

\begin{proof}
Set $R=1+12\delta$ and choose $j$ such that
$2^{-6}\leq2^j\delta<2^{-5}$.
By the dilation invariance of Fourier multiplier norms,
we may replace the multiplier in \eqref{eq:annulus-uniform}
by $u((R^2|\xi|^2-1)/\delta)$.
A direct calculation shows that on its support the variable
\[
v=2^j(1-|\xi|)
\]
lies in $[3/20,9/20]\subset(1/8,1/2)$.
Choose a fixed $\zeta\in C_c^\infty((1/8,1/2))$ equal to $1$
on this interval, and set
\[
\omega_\delta(v)=\zeta(v)
u\!\left(\frac{R^2(1-2^{-j}v)^2-1}{\delta}\right).
\]
Then, for all $\xi\in\mathbb R^2$,
\[
u\!\left(\frac{R^2|\xi|^2-1}{\delta}\right)
=\omega_\delta(2^j(1-|\xi|)).
\]
The cutoff $\zeta$ ensures that $\omega_\delta$ is supported
in the interval required by Carbery and
Seeger~\cite[Theorem~1.2]{CarbSee}.
Since $2^{-j}/\delta$ is uniformly bounded, we have
\[
\|\omega_\delta\|_{C^3}\leq C\|u\|_{C^3}.
\]
Consequently, the normalised profiles
$\omega_\delta/\|u\|_{C^3}$, for $u\not\equiv0$, form a
bounded family in the $L^4$-based Sobolev space of order $1$.

Applying \cite[Theorem~1.2]{CarbSee} with $N=1$ yields
\[
\left\|u\!\left(\frac{|\cdot|^2-1}{\delta}\right)\right\|_{M_4}
\leq C\|u\|_{C^3}j^{1/4}.
\]
Plancherel's theorem gives the corresponding $M_2$ bound
$\|u\|_\infty$.
Since $j\asymp\ell(\delta)$, interpolation and duality
establish \eqref{eq:annulus-uniform}.

The lower bound \eqref{eq:annulus-lower} follows from
\cite[(1.3)]{CarbSee}, whose Kakeya-type proof is given in
\cite[Lemma~2.3]{BCRS}, upon replacing the profile $\chi$
by its reflection $\chi(-\cdot)$.
For $p=2$, the lower bound also follows directly from
Plancherel's theorem.
\end{proof}

\begin{theorem}\label{thm:planar-log}
For every $4/3\leq p\leq4$, there are constants $c_p,C_p>0$
such that
\begin{equation}\label{eq:planar-log-allz}
c_p\left(\log\frac{e|z|}{d(z)}\right)^{\sigma_p}
\leq d(z)\|(\Delta-z)^{-1}\|_{p\to p}
\leq C_p\left(\log\frac{e|z|}{d(z)}\right)^{\sigma_p},
\qquad z\notin[0,\infty).
\end{equation}
In particular,
\begin{equation}\label{eq:planar-log-epsilon}
\varepsilon\|(\Delta-1-i\varepsilon)^{-1}\|_{p\to p}
\asymp_p\ell(\varepsilon)^{\sigma_p},
\qquad 0<\varepsilon\leq1/2.
\end{equation}
Moreover, if $1\leq p<4/3$ or $4<p\leq\infty$, then,
for sufficiently small $\varepsilon>0$,
\begin{equation}\label{eq:planar-outside-log}
\varepsilon\|(\Delta-1-i\varepsilon)^{-1}\|_{p\to p}
\asymp_p\varepsilon^{1/2-2\sigma_p}.
\end{equation}
\end{theorem}

\begin{remark}
The two-sided estimates in \eqref{eq:planar-outside-log}
follow from the resolvent estimates of Kwon and
Lee~\cite[Theorem~1.4]{KwonLee}.
\end{remark}

\begin{proof}
\emph{Upper bound.}
Fix $4/3\leq p\leq4$ and write
\[
s=|\xi|^2-1,\qquad
N_p(\varepsilon)
=\left\|\frac{\varepsilon}{|\cdot|^2-1-i\varepsilon}\right\|_{M_p}.
\]
Choose a smooth non-increasing function $\phi$ equal to $1$
on $(-\infty,-1/4]$ and to $0$ on $[1/4,\infty)$.
Set
\[
\chi(t)=\phi(t-1/2)-\phi(t+1/2).
\]
Then $\chi$ is non-negative, supported in $[-3/4,3/4]$,
and equal to $1$ on $[-1/4,1/4]$.

We first extend the upper bound in Lemma~\ref{lem:annulus-log}
to profiles with suitable decay.
For $g\in C^\infty(\mathbb R)$, set
\[
A(g)=\max_{0\leq k\leq3}\sup_{t\in\mathbb R}
(1+|t|)^{1+k}|g^{(k)}(t)|.
\]
If $A(g)<\infty$, then
\begin{equation}\label{eq:decaying-annular-profile}
\left\|g\!\left(\frac{|\cdot|^2-1}{\delta}\right)\right\|_{M_p}
\leq C_p A(g)\ell(\delta)^{\sigma_p},
\qquad 0<\delta\leq10^{-3}.
\end{equation}
Indeed, choose a non-negative integer $J$ such that
$2^J\delta\leq10^{-3}<2^{J+1}\delta$.
A telescoping sum gives
\begin{align*}
g(s/\delta)
&=u_0(s/\delta)
+\sum_{j=1}^J u_j\!\left(\frac{s}{2^j\delta}\right)
+ u_{\infty}(\xi),\\
u_0(t)&=g(t)\chi(t),\\
u_j(t)&=g(2^jt)\bigl[\chi(t)-\chi(2t)\bigr],\\
u_{\infty}(\xi)
&=g(s/\delta)\bigl[1-\chi(s/(2^J\delta))\bigr].
\end{align*}
All the profiles $u_j$ are supported in $(-1,1)$.
For $j\geq1$, the cutoff difference is supported where
$1/8\leq|t|\leq3/4$. Hence, by Leibniz's rule,
\[
\|u_j\|_{C^3}\leq C2^{-j}A(g),
\]
which also holds for $j=0$.
By Lemma~\ref{lem:annulus-log} and the inequality
$\ell(2^j\delta)\leq\ell(\delta)$, we obtain
\[
\sum_{j=0}^J
\left\|u_j\!\left(\frac{|\cdot|^2-1}{2^j\delta}\right)
\right\|_{M_p}
\leq C_p A(g)\ell(\delta)^{\sigma_p}
\sum_{j=0}^J2^{-j}.
\]

On the support of $u_{\infty}$, we have
$|s|\geq2^J\delta/4>10^{-3}/8$.
Since $2^J\delta\asymp10^{-3}$, direct differentiation
gives, for $|\alpha|\leq2$,
\[
|\partial_\xi^\alpha u_{\infty}(\xi)|
\leq C A(g)\delta
\left(
\mathbf1_{\{|\xi|\leq2\}}
+|\xi|^{-2-|\alpha|}\mathbf1_{\{|\xi|>2\}}
\right).
\]
Applying the Cauchy--Schwarz inequality with the weight
$(1+|x|^2)^{-1}\in L^2(\mathbb R^2)$ and using
Plancherel's theorem, we obtain
\[
\|u_{\infty}\|_{M_p}
\lesssim\|u_{\infty}^{\vee}\|_1
\lesssim\sum_{|\alpha|\leq2}
\|\partial_\xi^\alpha u_{\infty}\|_2
\lesssim A(g)\delta.
\]
Combining these estimates proves
\eqref{eq:decaying-annular-profile}.

We now apply \eqref{eq:decaying-annular-profile} to
$g(t)=(t-i)^{-1}$. Since $A(g)<\infty$, we obtain
\begin{equation}\label{eq:log-upper-N}
N_p(\varepsilon)
=\varepsilon\|(\Delta-1-i\varepsilon)^{-1}\|_{p\to p}
\leq C_p\ell(\varepsilon)^{\sigma_p},
\qquad 0<\varepsilon\leq10^{-3}.
\end{equation}
For $10^{-3}\leq\varepsilon\leq1/2$, the same estimate
follows from the Mihlin multiplier theorem, with a constant
uniform in $\varepsilon$.

\medskip
\noindent
\emph{Lower bound.}
Let
\[
P_h(t)=\frac{h}{\pi(t^2+h^2)}
\]
be the Poisson kernel on $\mathbb R$. We first claim that
\[
A(P_h*\chi-\chi)\leq C_\chi h\log(e/h),
\qquad 0<h\leq1/2.
\]
Indeed, since $\int_{\mathbb R}P_h(v)\,dv=1$, for
$0\leq k\leq3$ we have
\begin{align*}
|(P_h*\chi-\chi)^{(k)}(u)|
&\leq\int_{\mathbb R}P_h(v)
|\chi^{(k)}(u-v)-\chi^{(k)}(u)|\,dv\\
&\leq C_\chi h\int_{\mathbb R}
\frac{\min(|v|,1)}{v^2+h^2}\,dv\\
&\leq C_\chi h\log(e/h).
\end{align*}
For $|u|\leq2$, this gives the required bounds on the
weighted derivatives.
For $|u|\geq2$, differentiating the Poisson kernel yields
\[
|(P_h*\chi)^{(k)}(u)|
\leq\int_{\mathbb R}|\chi(v)|\,|P_h^{(k)}(u-v)|\,dv
\leq C_\chi h|u|^{-2-k}.
\]
Since $\chi^{(k)}(u)=0$ for $|u|\geq2$, multiplying by
$(1+|u|)^{k+1}$ proves the claim.

Let $c_{p,\chi}$ be the lower-bound constant in
Lemma~\ref{lem:annulus-log}, and let $C_p$ be the constant
in \eqref{eq:decaying-annular-profile}.
Choose $0<h_0\leq1/2$ sufficiently small that
\[
C_pC_\chi h\log(e/h)\leq c_{p,\chi}/2,
\qquad 0<h\leq h_0.
\]
Then \eqref{eq:decaying-annular-profile} gives
\[
\left\|(\chi-P_h*\chi)
\!\left(\frac{|\cdot|^2-1}{\delta}\right)\right\|_{M_p}
\leq\frac{c_{p,\chi}}2\ell(\delta)^{\sigma_p},
\qquad 0<h\leq h_0,
\]
provided $0<\delta\leq10^{-3}$.

For sufficiently small $\varepsilon>0$, choose a dyadic
$\delta$ such that
\[
\frac{\varepsilon}{h_0}\leq\delta
<\frac{2\varepsilon}{h_0},
\qquad h=\frac{\varepsilon}{\delta}.
\]
Thus $h_0/2<h\leq h_0$ and $\varepsilon=h\delta$.

We next compare the resolvent norms at nearby values of
the spectral parameter. For $\eta>0$, we have the identity
\[
\frac{\eta}{s-i\eta}-\frac{\varepsilon}{s-i\varepsilon}
=
\frac{\eta-\varepsilon}{\eta}
\frac{\eta}{s-i\eta}
\left(1+i\frac{\varepsilon}{s-i\varepsilon}\right).
\]
Taking multiplier norms gives
\[
N_p(\eta)
\leq N_p(\varepsilon)
+\frac{|\eta-\varepsilon|}{\eta}
N_p(\eta)(1+N_p(\varepsilon)).
\]
For $a=1+\delta v$, $|v|\leq1$, and
$\eta=\varepsilon/a$, we have
\[
\frac{|\eta-\varepsilon|}{\eta}
=|1-a|\leq\delta.
\]
Moreover, by \eqref{eq:log-upper-N},
\[
\delta(1+N_p(\varepsilon))
\leq\frac{2\varepsilon}{h_0}
\left(1+C_p\ell(\varepsilon)^{\sigma_p}\right)
\to 0
\qquad\text{as }\varepsilon\downarrow0.
\]
Absorbing the term involving $N_p(\eta)$, we obtain,
for sufficiently small $\varepsilon>0$,
\[
N_p\!\left(\frac{\varepsilon}{1+\delta v}\right)
\leq2N_p(\varepsilon),
\qquad |v|\leq1.
\]

The Poisson kernel representation now gives
\begin{equation}\label{eq:ray-Poisson-average}
(P_h*\chi)(s/\delta)
=
\frac{\delta}{2\pi i}\int_{\mathbb R}\chi(v)
\left[
\frac1{|\xi|^2-(1+\delta v)-i\varepsilon}
-\frac1{|\xi|^2-(1+\delta v)+i\varepsilon}
\right]\,dv.
\end{equation}
By dilation invariance and complex conjugation, for $a>0$,
\[
\left\|\frac1{|\cdot|^2-a\mp i\varepsilon}\right\|_{M_p}
=\frac1{\varepsilon}
N_p\!\left(\frac{\varepsilon}{a}\right).
\]
Combining this identity with the preceding comparison
of resolvent norms, we obtain
\begin{equation}\label{eq:ray-average-bound}
\left\|(P_h*\chi)
\!\left(\frac{|\cdot|^2-1}{\delta}\right)\right\|_{M_p}
\leq C_\chi h^{-1}N_p(\varepsilon).
\end{equation}

Since $\delta$ is dyadic and sufficiently small,
Lemma~\ref{lem:annulus-log} yields
\begin{align*}
c_{p,\chi}\ell(\delta)^{\sigma_p}
&\leq
\left\|\chi\!\left(\frac{|\cdot|^2-1}{\delta}\right)
\right\|_{M_p}\\
&\leq
\left\|(P_h*\chi)
\!\left(\frac{|\cdot|^2-1}{\delta}\right)\right\|_{M_p}\\
&\quad+
\left\|(\chi-P_h*\chi)
\!\left(\frac{|\cdot|^2-1}{\delta}\right)\right\|_{M_p}\\
&\leq C_\chi h^{-1}N_p(\varepsilon)
+\frac{c_{p,\chi}}2\ell(\delta)^{\sigma_p}.
\end{align*}
Rearranging gives
\[
N_p(\varepsilon)\geq c_{p,\chi}
h\ell(\delta)^{\sigma_p},
\]
with a possibly smaller constant $c_{p,\chi}>0$.
Since $h_0/2<h\leq h_0$ and
\[
\ell(\delta)=\ell(\varepsilon)+\log h
\asymp_{h_0}\ell(\varepsilon)
\]
for sufficiently small $\varepsilon$, this proves the lower
bound in \eqref{eq:planar-log-epsilon}.
For the remaining values of $\varepsilon$, we use
$N_p(\varepsilon)\geq1$, since the multiplier norm
dominates the $L^\infty$ norm of its symbol, while
$\ell(\varepsilon)$ is bounded on the remaining compact interval.

\medskip
\noindent
\emph{Passage to general spectral parameters.}
The estimates for general $z$ near the positive real axis
follow by dilation and complex conjugation, as in the proof
of Theorem~\ref{thm2}.
For the remaining spectral parameters, $d(z)\asymp|z|$.
After scaling to $|z|=1$, a uniform Mihlin multiplier
estimate gives the upper bound, while the supremum norm
of the multiplier symbol gives the lower bound. Rescaling,
we obtain
\[
d(z)^{-1}\leq\|(\Delta-z)^{-1}\|_{p\to p}
\leq C_p|z|^{-1}.
\]
Since $\log(e|z|/d(z))\asymp1$ in this region, this completes
the proof of \eqref{eq:planar-log-allz}.
\end{proof}

\begin{remark}
For the mollified disc multiplier, Carbery and
Seeger~\cite[Theorem~1.1]{CarbSee} obtain a logarithmic
loss of order $\log(1/\delta)$ at $p=4$ and $p=4/3$.
In contrast, the paired-window multiplier considered above
exhibits the smaller logarithmic loss $\ell(\delta)^{1/4}$.
For related square-function and maximal Bochner--Riesz
estimates, see Carbery~\cite{Carbery}.
\end{remark}

\section{Logarithmic resolvent growth and critical local smoothing}
\label{sec:higher}

Throughout this section, we assume that $n\geq3$. Set
\[
p_c=\frac{2n}{n-1},\qquad
p_c'=\frac{2n}{n+1},
\]
and, for $1\leq p\leq\infty$, put
\[
\sigma_p=\left|\frac1p-\frac12\right|,
\qquad
\beta(p)=n\sigma_p-\frac12.
\]
Recall that
\[
N_p(\varepsilon)
=\varepsilon\|(\Delta-1-i\varepsilon)^{-1}\|_{p\to p},
\qquad
\ell(\varepsilon)=\log(e/\varepsilon).
\]

Let $D=-i\nabla$, $|D|=\sqrt{\Delta}$, and
$U(t)=e^{-it|D|}$. For
$\varphi\in C_c^\infty(\mathbb R^n\setminus\{0\})$,
we define the frequency localisation operator
$P_N=\varphi(D/N)$ by
\[
\widehat{P_N f}(\xi)
=\varphi(\xi/N)\widehat f(\xi).
\]

We consider the following logarithmic refinement of the
critical local smoothing estimate.

\begin{conjecture}[Sharp logarithmic local smoothing]
\label{conj:sharp-log-local-smoothing}
For every $\varphi\in C_c^\infty(\mathbb R^n\setminus\{0\})$,
there exists a constant $C_{n,\varphi}>0$ such that
\begin{equation}\label{eq:highd-local-smoothing}
\|U(t)P_N f\|_{L^{p_c}(\mathbb R^n\times[1,2])}
\leq C_{n,\varphi}(\log N)^{1/p_c}\|f\|_{p_c},
\qquad N\geq2.
\end{equation}
\end{conjecture}

\begin{remark}
The recent preprint~\cite[Theorems~1.1 and~1.2]{OpenAILocalSmoothing}
establishes the Euclidean local smoothing conjecture with
an arbitrarily small loss of derivatives and obtains a
logarithmic bound with exponent $2/p_c$ at the critical
exponent $p_c$.
The focusing example in
\cite[Proposition~8.1]{OpenAILocalSmoothing}
shows that the logarithmic exponent cannot be smaller than
$1/p_c$.

Evidence supporting Conjecture~\ref{conj:sharp-log-local-smoothing}
is provided by the validity of the sharp logarithmic estimate
under additional angular regularity assumptions; see
\cite[Appendix~B]{OpenAILocalSmoothing}.
The conjecture is also consistent with the predicted sharp
logarithmic bounds for the endpoint spherical extension and
Kakeya maximal estimates; see
\cite[Section~9]{OpenAILocalSmoothing}.

Thus, \eqref{eq:highd-local-smoothing} is the conjecturally
optimal logarithmic refinement of the critical local smoothing
estimate. The usual formulation with an arbitrarily small
loss $N^\eta$, $\eta>0$, does not distinguish between these
logarithmic rates.
\end{remark}

\begin{theorem}[Sharp resolvent growth under critical local smoothing]
\label{thm:higher-log}
Assume that the critical local smoothing estimate
\eqref{eq:highd-local-smoothing} holds.
Then, for every $1\leq p\leq\infty$,
\begin{equation}\label{eq:higher-log}
N_p(\varepsilon)\asymp_{n,p}
\begin{cases}
\ell(\varepsilon)^{(n-1)\sigma_p},
    & p_c'\leq p\leq p_c,\\[2mm]
\varepsilon^{-\beta(p)},
    & p\notin[p_c',p_c],
\end{cases}
\qquad 0<\varepsilon\leq1/2.
\end{equation}
Equivalently, for every $z\notin[0,\infty)$,
\begin{equation}\label{eq:higher-allz}
d(z)\|(\Delta-z)^{-1}\|_{p\to p}
\asymp_{n,p}
\begin{cases}
\displaystyle
\left(\log\frac{e|z|}{d(z)}\right)^{(n-1)\sigma_p},
    & p_c'\leq p\leq p_c,\\[3mm]
\displaystyle
\left(\frac{|z|}{d(z)}\right)^{\beta(p)},
    & p\notin[p_c',p_c].
\end{cases}
\end{equation}
The implicit constants are independent of $\varepsilon$
and $z$, respectively.

Moreover, the lower bounds in \eqref{eq:higher-log} and
\eqref{eq:higher-allz} hold without assuming
\eqref{eq:highd-local-smoothing}.
\end{theorem}

We first consider the exterior range
$p\notin[p_c',p_c]$.
In a subrange, the sharp resolvent estimates are already
known unconditionally; see Kwon and
Lee~\cite[Theorem~1.4]{KwonLee}.
Related improvements in the theory of oscillatory integral
operators were obtained by Guo, Wang and Zhang~\cite{GWZ}.

\begin{lemma}\label{lem:critical}
Suppose that $(\mathrm{BR}_q^\delta)$ holds for every
$1<q<p_c'$ and every $\delta>\beta(q)$.
Then $(\mathrm{R}_p^{\beta(p)})$ holds for
$1<p<p_c'$ and $p_c<p<\infty$. In particular, in this range,
\[
N_p(\varepsilon)\lesssim_{n,p}\varepsilon^{-\beta(p)},
\qquad 0<\varepsilon\leq1/2.
\]
\end{lemma}

\begin{proof}
Fix $1<q<p_c'$ and choose $q<q_0<p_c'$.
By Tao~\cite[Theorems~3.1 and~3.2]{Tao1998},
the Bochner--Riesz hypothesis at $q_0$ implies the
weak-type endpoint Bochner--Riesz estimate at $q$.
Hence, by dilation,
\begin{equation*}
\sup_{t>0}
\|B_t^{\beta(q)}(\Delta)\|_{L^q\to L^{q,\infty}}
<\infty.
\end{equation*}

Thus, pairing the integral representation \eqref{eq:R-BR}
with Schwartz functions $f$ and $g$, and using Lorentz
space duality together with the integral estimate in the
proof of Theorem~\ref{thm:almost}, we obtain
\begin{align*}
|\langle(\Delta-z)^{-1}f,g\rangle|
&\lesssim
\|f\|_q\|g\|_{L^{q',1}}
\int_0^\infty
\frac{t^{\beta(q)}}{|t-z|^{2+\beta(q)}}\,dt\\
&\lesssim
\frac{|z|^{\beta(q)}}{d(z)^{1+\beta(q)}}
\|f\|_q\|g\|_{L^{q',1}}.
\end{align*}
By duality and density, it follows that
\begin{equation}\label{eq:critical-weak-resolvent}
\|(\Delta-z)^{-1}\|_{L^q\to L^{q,\infty}}
\lesssim_{n,q}
\frac{|z|^{\beta(q)}}{d(z)^{1+\beta(q)}},
\qquad z\notin[0,\infty).
\end{equation}

Now fix $1<p<p_c'$ and choose
$1<q_-<p<q_+<p_c'$. Since
\[
\beta(q)=\frac{n}{q}-\frac{n+1}{2}
\]
is affine in $1/q$ throughout this range, Marcinkiewicz
interpolation between the weak-type estimates
\eqref{eq:critical-weak-resolvent} at $q_-$ and $q_+$
yields
\[
\|(\Delta-z)^{-1}\|_{p\to p}
\lesssim_{n,p}
\frac{|z|^{\beta(p)}}{d(z)^{1+\beta(p)}}.
\]
Duality and complex conjugation extend this estimate to
$p_c<p<\infty$, completing the proof.
\end{proof}

\begin{lemma}\label{lem:kakeya-resolvent}
Let $n\geq2$ and $1<p<\infty$. Then, without any local
smoothing assumption,
\[
N_p(\varepsilon)\gtrsim_{n,p}
\ell(\varepsilon)^{(n-1)\sigma_p},
\qquad 0<\varepsilon\leq1/2.
\]
\end{lemma}

\begin{proof}
We use the quantitative radial multiplier estimate of
Fern\'andez-Delgado and de la Salle
\cite[Theorem~6.2 and Lemma~6.3]{FernandezDelgadoDeLaSalle}.
For every bounded real-valued function $m$ on $(0,\infty)$
such that $m(|D|)$ is bounded on $L^p(\mathbb R^n)$,
their result gives
\begin{equation}\label{eq:kakeya-radial-block}
(1+j)^{(n-1)\sigma_p}
\|W_j*(m\circ\exp)\|_{L^\infty(\mathbb R)}
\lesssim_{n,p}\|m(|D|)\|_{p\to p},
\qquad j\geq1,
\end{equation}
where $W_j(t)=2^jW(2^jt)$ is a one-dimensional
Littlewood--Paley kernel.

Choose
\[
\widehat W(\xi)=\eta(\xi)-\eta(2\xi),
\]
where $\eta\in C_c^\infty(\mathbb R)$ is even, equal to $1$
near zero and non-increasing in $|\xi|$. Together with
$\eta$, these functions form a dyadic partition of unity,
since
\[
\eta(\xi)+\sum_{k=1}^j\widehat W(2^{-k}\xi)
=\eta(2^{-j}\xi)\to 1.
\]
In particular, $W$ is real-valued and even, while
$\widehat W$ is non-negative and not identically zero.

Consider the imaginary part of the normalised resolvent
symbol,
\[
m_\varepsilon(r)
=\Ima\frac{\varepsilon}{r^2-1-i\varepsilon}
=\frac{\varepsilon^2}{(r^2-1)^2+\varepsilon^2}.
\]
For each fixed $\varepsilon>0$, the resolvent symbols are
$L^p$ multipliers by the Mihlin multiplier theorem.
By complex conjugation, the two resolvents have the same
operator norm. Hence
\[
m_\varepsilon(|D|)
=\frac{\varepsilon}{2i}
\big[(\Delta-1-i\varepsilon)^{-1}
-(\Delta-1+i\varepsilon)^{-1}\big],
\]
and consequently
\[
\|m_\varepsilon(|D|)\|_{p\to p}
\leq N_p(\varepsilon).
\]

Choose $j=\lceil\log_2(1/\varepsilon)\rceil$ and set
$a=2^j\varepsilon$, so that $1\leq a<2$.
Since
\[
(m_\varepsilon\circ\exp)(t)
=\frac{\varepsilon^2}{(e^{2t}-1)^2+\varepsilon^2},
\]
the change of variables $u=2^jt$ and the evenness of $W$
give
\begin{align*}
\big(W_j*(m_\varepsilon\circ\exp)\big)(0)
&=\int_{\mathbb R}2^jW(-2^jt)
\frac{\varepsilon^2}{(e^{2t}-1)^2+\varepsilon^2}\,dt\\
&=\int_{\mathbb R}W(u)
\frac{a^2}{a^2+X_j(u)^2}\,du,
\end{align*}
where
\[
X_j(u)=2^j\big(e^{2^{1-j}u}-1\big).
\]
For every fixed $u\in\mathbb R$, we have $X_j(u)\to2u$
as $j\to\infty$. Moreover, uniformly for $1\leq a\leq2$,
\[
\left|
\frac{a^2}{a^2+X_j(u)^2}
-\frac{a^2}{a^2+4u^2}
\right|
\leq\min\{1,|X_j(u)^2-4u^2|\}.
\]
Since $W\in L^1(\mathbb R)$, the dominated convergence
theorem yields
\begin{equation}\label{error}
\begin{aligned}
&\left|
\big(W_j*(m_\varepsilon\circ\exp)\big)(0)
-\int_{\mathbb R}W(u)\frac{a^2}{a^2+4u^2}\,du
\right|\\
&\qquad\leq
\int_{\mathbb R}|W(u)|
\min\{1,|X_j(u)^2-4u^2|\}\,du
\longrightarrow0
\end{aligned}
\end{equation}
as $j\to\infty$, uniformly for $1\leq a\leq2$.

It remains to establish a uniform positive lower bound
for the comparison integral. With the Fourier transform
normalisation
$\widehat f(\xi)=\int_{\mathbb R}f(u)e^{-iu\xi}\,du$,
the Fourier transform of $a^2/(a^2+4u^2)$ is
$(\pi a/2)e^{-a|\xi|/2}$.
Thus, by Fourier inversion and the evenness and
non-negativity of $\widehat W$,
\begin{align*}
\int_{\mathbb R}W(u)\frac{a^2}{a^2+4u^2}\,du
&=\frac a4\int_{\mathbb R}
\widehat W(\xi)e^{-a|\xi|/2}\,d\xi\\
&\geq\frac14\int_{\mathbb R}
\widehat W(\xi)e^{-|\xi|}\,d\xi\\
&=:c_W>0.
\end{align*}
By \eqref{error}, for all sufficiently large $j$,
\[
\|W_j*(m_\varepsilon\circ\exp)\|_\infty
\geq c_W/2.
\]
Combining this estimate with \eqref{eq:kakeya-radial-block}
and using $1+j\asymp\ell(\varepsilon)$, we obtain
\[
N_p(\varepsilon)
\gtrsim_{n,p}(1+j)^{(n-1)\sigma_p}
\asymp_{n,p}\ell(\varepsilon)^{(n-1)\sigma_p}
\]
for all sufficiently small $\varepsilon>0$.

For the remaining values of $\varepsilon$, the estimate
follows from $N_p(\varepsilon)\geq1$, since the normalised
resolvent symbol has modulus one on the unit sphere and
$\ell(\varepsilon)$ is bounded on the remaining interval.
\end{proof}

\begin{lemma}\label{lem:highd-wave-transfer}
Suppose that \eqref{eq:highd-local-smoothing} holds with
logarithmic exponent $\gamma\geq0$ in place of $1/p_c$.
Then
\[
N_{p_c}(\varepsilon)\lesssim\ell(\varepsilon)^\gamma,
\qquad 0<\varepsilon\leq1/2.
\]
\end{lemma}

\begin{proof}
Let $g$ have Fourier support in the annulus
$\{1/2\leq|\xi|\leq2\}$ and set $g_R(x)=g(Rx)$,
where $R\geq2$. Choose the cutoff $\varphi$ in
\eqref{eq:highd-local-smoothing} to be equal to $1$
on this annulus. Since
$\widehat{g_R}(\xi)=R^{-n}\widehat g(\xi/R)$,
we have $P_Rg_R=g_R$.
Using the scaling identity
\[
U(T)g_R(x)=(U(RT)g)(Rx)
\]
and the changes of variables $y=Rx$ and $t=RT$, we obtain
\begin{align*}
&R^{-(n+1)/p_c}
\|U(t)g\|_{L^{p_c}(\mathbb R^n\times[R,2R])}\\
&\qquad=
\|U(T)P_Rg_R\|_{L^{p_c}(\mathbb R^n\times[1,2])}\\
&\qquad\leq
C(\log R)^\gamma R^{-n/p_c}\|g\|_{p_c}.
\end{align*}
Consequently,
\begin{equation}\label{eq:highd-rescaled-wave}
\|U(t)g\|_{L^{p_c}(\mathbb R^n\times[R,2R])}
\leq C R^{1/p_c}(\log R)^\gamma\|g\|_{p_c},
\qquad R\geq2.
\end{equation}

We now establish a more general implication from wave
estimates to resolvent estimates.
Fix $1<p<\infty$ and suppose that, for every $g$ with
Fourier support in the above annulus,
\begin{equation}\label{eq:highd-wave-bound}
\|U(t)g\|_{L^p(\mathbb R^n\times[R,2R])}
\leq C R^{1/p+s}(\log R)^\gamma\|g\|_p,
\qquad R\geq2,
\end{equation}
where $s,\gamma\geq0$. We claim that
\begin{equation}\label{eq:highd-wave-to-resolvent}
N_p(\varepsilon)
\leq C\varepsilon^{-s}\ell(\varepsilon)^\gamma,
\qquad 0<\varepsilon\leq1/2.
\end{equation}

Choose $\psi\in C_c^\infty((1/2,2))$ equal to $1$
in a neighbourhood of $1$, and write
$\lambda=\sqrt{1+i\varepsilon}=a+ib$, where $a,b>0$.
Then
\[
a^2=\frac{1+\sqrt{1+\varepsilon^2}}2,
\qquad b=\frac{\varepsilon}{2a},
\]
so that $a\asymp1$ and $b\asymp\varepsilon$.
For a Schwartz function $f$, set
\[
g=\frac{\psi(|D|)}{|D|+\lambda}f.
\]
The symbol $\psi(|\xi|)/(|\xi|+\lambda)$ is supported
in a fixed annulus and has uniformly bounded derivatives.
Its inverse Fourier transform therefore has uniformly
bounded $L^1$ norm, and hence
\[
\|g\|_p\leq C\|f\|_p.
\]
The scalar identities
\[
i\int_0^\infty e^{it\lambda}e^{-it\rho}\,dt
=\frac1{\rho-\lambda},
\qquad
(\rho-\lambda)(\rho+\lambda)=\rho^2-1-i\varepsilon
\]
give the representation
\[
\psi(|D|)(\Delta-1-i\varepsilon)^{-1}f
=i\int_0^\infty e^{it\lambda}U(t)g\,dt.
\]
The integral converges in $L^2$ since
$|e^{it\lambda}|=e^{-bt}$.
The estimates below also establish its absolute
convergence in $L^p$.

For $0\leq t\leq2$, choose
$\chi\in C_c^\infty((1/4,4))$ equal to $1$ on $[1/2,2]$.
Then $U(t)g=U(t)\chi(|D|)g$.
The symbols $e^{-it|\xi|}\chi(|\xi|)$ have uniformly
bounded derivatives on their fixed support, and the
corresponding convolution kernels have uniformly
bounded $L^1$ norms. Thus,
\[
\int_0^2 e^{-bt}\|U(t)g\|_p\,dt
\leq C\|f\|_p.
\]
On each dyadic interval $[R,2R]$, H\"older's inequality
in $t$ and \eqref{eq:highd-wave-bound} yield
\begin{align*}
\int_R^{2R}e^{-bt}\|U(t)g\|_p\,dt
&\leq e^{-bR}R^{1-1/p}
\|U(t)g\|_{L^p(\mathbb R^n\times[R,2R])}\\
&\leq C e^{-c\varepsilon R}
R^{1+s}(\log R)^\gamma\|f\|_p.
\end{align*}
Combining these estimates with the integral representation,
we obtain
\[
\varepsilon
\|\psi(|D|)(\Delta-1-i\varepsilon)^{-1}\|_{p\to p}
\leq C\varepsilon
\left(
1+\sum_{\substack{R\geq2\\R\ {\rm dyadic}}}
e^{-c\varepsilon R}R^{1+s}(\log R)^\gamma
\right).
\]

We split the sum at $R=\varepsilon^{-1}$.
For $R\leq\varepsilon^{-1}$, we have
$\log R\leq\ell(\varepsilon)$, and hence
\[
\varepsilon
\sum_{\substack{2\leq R\leq\varepsilon^{-1}\\
R\ {\rm dyadic}}}
e^{-c\varepsilon R}R^{1+s}(\log R)^\gamma
\leq C_s\varepsilon^{-s}\ell(\varepsilon)^\gamma.
\]
For the remaining terms, let $R_0$ be the smallest
dyadic number greater than $\varepsilon^{-1}$ and
write $R=2^kR_0$, $k\geq0$.
Since
\[
2^k<\varepsilon R\leq2^{k+1},
\qquad
\log R\lesssim(1+k)\ell(\varepsilon),
\]
their contribution is bounded by
\[
C\varepsilon^{-s}\ell(\varepsilon)^\gamma
\sum_{k\geq0}e^{-c2^k}2^{k(1+s)}(1+k)^\gamma
\leq C_{s,\gamma}
\varepsilon^{-s}\ell(\varepsilon)^\gamma.
\]
Consequently,
\[
\varepsilon
\|\psi(|D|)(\Delta-1-i\varepsilon)^{-1}\|_{p\to p}
\leq C\varepsilon^{-s}\ell(\varepsilon)^\gamma.
\]

It remains to estimate the complementary multiplier.
Since $1-\psi(|\xi|)$ vanishes in a neighbourhood of the
unit sphere, direct differentiation gives
\[
\left|\partial_\xi^\alpha
\left[
\varepsilon\frac{1-\psi(|\xi|)}
{|\xi|^2-1-i\varepsilon}
\right]\right|
\leq C_\alpha\varepsilon
(1+|\xi|)^{-2-|\alpha|}.
\]
Indeed, on the support of the numerator the denominator
is uniformly bounded away from zero, and for
$|\xi|\geq2$ its modulus is comparable to $|\xi|^2$.
The Mihlin multiplier theorem therefore yields
\[
\varepsilon
\|(I-\psi(|D|))(\Delta-1-i\varepsilon)^{-1}\|_{p\to p}
\leq C_p\varepsilon.
\]
Combining the two multiplier estimates proves
\eqref{eq:highd-wave-to-resolvent}.

Finally, taking $p=p_c$ and $s=0$, and using
\eqref{eq:highd-rescaled-wave}, we obtain
\[
N_{p_c}(\varepsilon)
\lesssim\ell(\varepsilon)^\gamma,
\]
as required.
\end{proof}

\begin{proof}[Proof of Theorem~\ref{thm:higher-log}]
\emph{The critical and interior range.}
By Lemma~\ref{lem:highd-wave-transfer},
\[
N_{p_c}(\varepsilon)
\lesssim\ell(\varepsilon)^{1/p_c},
\]
while Plancherel's theorem gives $N_2(\varepsilon)=1$.
For $2\leq p\leq p_c$, write
\[
\frac1p=\frac{1-\theta}{2}+\frac{\theta}{p_c}.
\]
Then $\theta=2n\sigma_p$, and interpolation yields
\[
N_p(\varepsilon)
\lesssim\ell(\varepsilon)^{\theta/p_c}
=\ell(\varepsilon)^{(n-1)\sigma_p}.
\]
Since $N_p(\varepsilon)=N_{p'}(\varepsilon)$ by duality
and complex conjugation, the same upper bound holds for
$p_c'\leq p\leq2$.
The matching lower bound follows from
Lemma~\ref{lem:kakeya-resolvent}.

\medskip
\noindent
\emph{The exterior range.}
For the upper bound, we use the classical implication
from local smoothing to Bochner--Riesz estimates.
Since $(\log N)^{1/p_c}\lesssim_\eta N^\eta$ for every
$\eta>0$, interpolating \eqref{eq:highd-local-smoothing}
with the fixed-time estimate
\[
\sup_{1\leq T\leq2}
\|U(T)P_N\|_{\infty\to\infty}
\lesssim N^{(n-1)/2}
\]
gives the local smoothing estimate
\[
\|U(t)P_N f\|_{L^r(\mathbb R^n\times[1,2])}
\lesssim_{\eta,r,\varphi}
N^{\beta(r)+\eta}\|f\|_r,
\qquad p_c<r<\infty,
\]
where we have used the identity
\[
\left(1-\frac{p_c}{r}\right)\frac{n-1}{2}
=\beta(r).
\]
By Beltr\'an, Hickman and Sogge~\cite[Proposition~39]{BHS}
and duality, $(\mathrm{BR}_q^\delta)$ therefore holds for
every $1<q<p_c'$ and every $\delta>\beta(q)$.
Lemma~\ref{lem:critical} now yields
\[
N_p(\varepsilon)\lesssim\varepsilon^{-\beta(p)},
\qquad 1<p<p_c'\ \text{or}\ p_c<p<\infty.
\]
At $p=1$ and $p=\infty$, the corresponding two-sided
estimates follow directly from Kwon and
Lee~\cite[Theorem~1.4]{KwonLee}.

For the lower bound in the exterior range with
$1<p<\infty$, we restrict the resolvent to radial functions
and apply \eqref{eq:bessel-outside} with $d=n$.
This gives
\[
N_p(\varepsilon)\gtrsim\varepsilon^{-\beta(p)}
\]
for sufficiently small $\varepsilon>0$.
For the remaining values of $\varepsilon$, the estimate
follows from $N_p(\varepsilon)\geq1$.
This completes the proof of \eqref{eq:higher-log}.

\medskip
\noindent
\emph{Passage to general spectral parameters.}
Since the cases $p=1$ and $p=\infty$ are already covered
by \cite[Theorem~1.4]{KwonLee}, it remains to consider
$1<p<\infty$.
The estimates in \eqref{eq:higher-allz} for $z$ near the
positive real axis follow from \eqref{eq:higher-log}
by dilation and complex conjugation, as in the proof of
Theorem~\ref{thm:planar-log}.
Away from the positive real axis, we have $d(z)\asymp|z|$.
The standard uniform multiplier estimates in this region
give
\[
\|(\Delta-z)^{-1}\|_{p\to p}\lesssim_{n,p}|z|^{-1},
\]
whereas the lower bound follows from
\[
d(z)\|(\Delta-z)^{-1}\|_{p\to p}
\geq d(z)\sup_{\xi\in\mathbb R^n}
\frac1{\big||\xi|^2-z\big|}=1.
\]
Since
\[
\log\frac{e|z|}{d(z)}\asymp1,
\qquad
\frac{|z|}{d(z)}\asymp1
\]
in this region, we obtain \eqref{eq:higher-allz}.
This completes the proof.
\end{proof}

\section{Resolvent bounds from spectral restriction estimates}
\label{sec:restriction}

Spectral restriction estimates provide an alternative proof
of the exterior resolvent bounds, which extends beyond
Euclidean space. We work in the setting of Guillarmou,
Hassell and the second author~\cite[Theorem~1.1]{GHS}.

\begin{proposition}\label{prop:restriction-logfree}
Let $L\geq0$ be a self-adjoint operator on $L^2(X,\mu)$,
where $(X,d,\mu)$ is a metric measure space satisfying
\[
cr^n\leq\mu(B(x,r))\leq Cr^n,
\qquad x\in X,\quad r>0,
\]
with $n\geq3$.
Suppose that $\cos(t\sqrt L)$ has finite propagation speed,
that is,
\[
\mathbf1_F\cos(t\sqrt L)\mathbf1_E=0
\quad\text{whenever}\quad
\operatorname{dist}(E,F)>|t|.
\]
Assume also that the spectral measure of $\sqrt L$ is
absolutely continuous and that, for some
$1\leq p\leq 2n/(n+1)$, its density satisfies
\begin{equation}\label{eq:restriction-for-logfree}
\left\|\frac{dE_{\sqrt L}}{d\lambda}(\lambda)\right\|_{p\to p'}
\leq C\lambda^{n(1/p-1/p')-1}
\end{equation}
for almost every $\lambda>0$.
Let $\beta(p)=n(1/p-1/2)-1/2$. Then
\begin{equation}\label{eq:resolvent-logfree-restriction}
\|(L-z)^{-1}\|_{p\to p}
\leq C_p\frac{|z|^{\beta(p)}}{d(z)^{1+\beta(p)}},
\qquad z\notin[0,\infty).
\end{equation}
The same estimate holds on $L^{p'}$ by duality.
In particular,
\[
\varepsilon\|(L-1-i\varepsilon)^{-1}\|_{p\to p}
\leq C_p\varepsilon^{-\beta(p)},
\qquad 0<\varepsilon\leq1/2.
\]
\end{proposition}

\begin{proof}
Put $a_p=n(1/p-1/2)$, $s=|z|^{1/2}$ and
$w=\sqrt{-z/|z|}$, with $\Rea w>0$.
Then $|w|=1$ and
\[
\Rea w\asymp d(z)/|z|.
\]
Indeed, for $\Rea z\leq0$, both sides are comparable to one,
whereas for $\Rea z>0$ we use
$2\Rea w\,|\Ima w|=|\Ima z|/|z|$ and
$|\Ima w|\geq1/\sqrt2$.
The Laplace transform of the cosine and the spectral theorem
give, on $L^2$,
\begin{equation}\label{eq:cos-resolvent-logfree}
(L-z)^{-1}
=s^{-2}w^{-1}\int_0^\infty
e^{-wt}\cos(t\sqrt L/s)\,dt.
\end{equation}

Choose a non-negative $\chi\in C_c^\infty((1/2,2))$
such that $\sum_{j\in\mathbb Z}\chi(2^{-j}t)=1$ for $t>0$.
For $R=2^j$, set
\[
m_R(u)=w^{-1}\int_0^\infty
\chi(t/R)e^{-wt}\cos(tu)\,dt,
\qquad T_R=m_R(\sqrt L/s).
\]
For $f\in L^p\cap L^2$, by
\eqref{eq:restriction-for-logfree} and the change of
variables $\lambda=su$, we obtain
\begin{align}
\|T_Rf\|_2^2
&=\int_0^\infty |m_R(\lambda/s)|^2
\,d\langle E_{\sqrt L}(\lambda)f,f\rangle
\notag\\
&\lesssim s^{2a_p}\|f\|_p^2
\int_0^\infty |m_R(u)|^2u^{2a_p-1}\,du.
\label{eq:restriction-p2-logfree}
\end{align}
By finite propagation, $T_R$ has propagation at most $2R/s$.
Hence \cite[Lemma~2.7]{GHS} gives
\[
\|T_R\|_{p\to p}
\lesssim (R/s)^{a_p}\|T_R\|_{p\to2}
\lesssim R^{a_p}
\left(\int_0^\infty
|m_R(u)|^2u^{2a_p-1}\,du\right)^{1/2}.
\]

For $R\leq1$, the change of variables $t=Rv$ and repeated
integration by parts give
\[
|m_R(u)|\leq C_N R(1+Ru)^{-N},
\]
since all derivatives of $\chi(v)e^{-Rwv}$ are uniformly
bounded. Taking $N>a_p$ and changing variables in the
weighted integral yields
\begin{equation}\label{eq:shorttime-logfree}
\|T_R\|_{p\to p}
\lesssim R^{a_p}R^{1-a_p}=R.
\end{equation}

For $R>1$, put $b=|\Ima w|\leq1$.
Integrating by parts as above, but retaining the oscillation
$e^{-it\Ima w}$ in the phase, we obtain
\[
|m_R(u)|\leq C_N R e^{-cR\Rea w}
\bigl((1+R|u-b|)^{-N}
+(1+R(u+b))^{-N}\bigr).
\]
Indeed, the derivatives of $\chi(v)e^{-Rv\Rea w}$
are bounded by
\[
C_N(1+R\Rea w)^N e^{-(R/2)\Rea w}
\leq C_N'e^{-cR\Rea w}.
\]
Since $a_p>1/2$, the weight $u^{2a_p-1}$ is bounded on
$[0,2]$, while $|u-b|\geq u/2$ for $u\geq2$.
Integrating separately over these two intervals gives
\begin{equation}\label{eq:multiplier-weighted-L2-logfree}
\int_0^\infty |m_R(u)|^2u^{2a_p-1}\,du
\lesssim R e^{-cR\Rea w}.
\end{equation}
Consequently,
\begin{equation}\label{eq:dyadic-Lp-logfree}
\|T_R\|_{p\to p}
\lesssim R^{a_p+1/2}e^{-cR\Rea w},
\qquad R>1.
\end{equation}

Combining \eqref{eq:shorttime-logfree} and
\eqref{eq:dyadic-Lp-logfree}, we obtain
\begin{align*}
\|(L-z)^{-1}\|_{p\to p}
&\lesssim s^{-2}
\left(\sum_{R\leq1}R
+\sum_{R>1}R^{a_p+1/2}e^{-cR\Rea w}\right)\\
&\lesssim |z|^{-1}(\Rea w)^{-a_p-1/2},
\end{align*}
where the sums are over dyadic $R$ and the second sum
is split at $R=(\Rea w)^{-1}$.
The series converges in operator norm on $L^p$ and agrees
with \eqref{eq:cos-resolvent-logfree} on $L^p\cap L^2$.
Since $a_p+1/2=1+\beta(p)$ and
$\Rea w\asymp d(z)/|z|$, this proves
\eqref{eq:resolvent-logfree-restriction}.
The dual assertion follows from the adjoint identity
$((L-z)^{-1})^*=(L-\overline z)^{-1}$.
\end{proof}

\begin{remark}
The volume and finite propagation assumptions allow us
to pass from $L^p\to L^2$ estimates to $L^p\to L^p$ estimates.
They do not, however, imply the restriction estimate
\eqref{eq:restriction-for-logfree}. For instance, the identity
operator on $\mathbb R^n$ has propagation zero for its
cosine family but its spectral measure has an atom.

For the Euclidean Laplacian, the Stein--Tomas theorem gives
\eqref{eq:restriction-for-logfree} for
$1\leq p\leq2(n+1)/(n+3)$, and the resulting resolvent
estimates are sharp by the lower bounds established in
Section~\ref{sec:higher}.
Guillarmou, Hassell and the second author
\cite[Theorem~1.3]{GHS} establish the same restriction
estimate at all energies for Schr\"odinger operators on
nontrapping asymptotically conic manifolds under the
hypotheses of that theorem; see also
\cite[Corollary~1.7]{GHS}.
Proposition~\ref{prop:restriction-logfree} therefore applies
to these operators in the same range of $p$, without
requiring Euclidean dilation symmetry.
\end{remark}

\medskip
\noindent
\textbf{Acknowledgements.}
Both authors were supported by the Australian Research
Council Discovery Grant DP200101065.
DH was also supported by the China Postdoctoral Science
Foundation (No.~2026T190831) and the National Natural
Science Foundation of China (No.~42381947).

\medskip
\noindent
\textbf{Declaration on the use of AI tools.}
During the final stages of preparing this manuscript,
the authors used AI tools to assist with proofreading,
improving the exposition, checking consistency, and
exploring alternative proof strategies.
All mathematical arguments, claims and results were
independently verified by the authors, who take full
responsibility for the content of the manuscript.

\bibliographystyle{abbrv}

\end{document}